\documentclass[reqno,a4paper]{amsart}

\usepackage{setup}

\title{Hochschild cohomology of almost gentle algebras}

\author[Bråthen Kristoffersen]{Reidar Bråthen Kristoffersen}
\address{Department of Mathematical Sciences\\ 
        NTNU\\ 
        NO-7491 Trondheim\\ 
        Norway}
\email{kristoffersenreidar@gmail.com}
\author[Haugland]{Johanne Haugland}
\address{Faculty of Mathematics\\
Ruhr-Universität Bochum\\
44780 Bochum\\
Germany \newline \indent
Department of Mathematical Sciences\\ 
        NTNU\\ 
        NO-7491 Trondheim\\ 
        Norway
}
\email{johanne.haugland@ntnu.no}

\usepackage{url}
\begin{document}

\begin{abstract}
Hochschild cohomology is a powerful invariant of algebras with applications in many different areas of mathematics. Although this invariant is often difficult to compute, an explicit description of the Hochschild cohomology of any gentle algebra has been obtained by Chaparro, Schroll, Solotar and Suárez-Álvarez. We develop an analogue of this theory for the much bigger class of almost gentle algebras. In doing so, we pass from the tame to the wild side of the tame-wild dichotomy, as almost gentle algebras are generally of wild representation type. Our main theorem describes a basis for the Hochschild cohomology of an almost gentle algebra that can be explicitly computed in terms of the quiver with relations. As an application, we provide an affirmative answer to Happel's question for the class of almost gentle algebras. We furthermore use our main result to describe a basis for the Hochschild cohomology of a radical square zero algebra, recovering the formulas for the dimension in each degree given by Cibils.
\end{abstract}

\maketitle

\vspace{-1.5em}
\tableofcontents
\vspace{-3em}

\section{Introduction}
\emph{Hochschild cohomology} is a powerful tool recording important information about rings and algebras. It is invariant under Morita equivalence, and more generally under derived equivalence \cite{DerivedEquiv}. Since its introduction in \cite{TheHochchild}, Hochschild cohomology has had a significant impact on several different research areas, ranging from representation theory, algebraic topology, Lie theory and algebraic geometry to functional analysis, mathematical physics and string theory \cites{CohenJones,GerstenhaberSchack,StringThry,Keller04,Keller06,HHAplications,Kontsevich03,Kontsevich95,SharapovSkvortsov,SinclairSmith,HochschildWitherspoon}. 

An example of a major application of Hochschild cohomology in the representation theory of finite-dimensional algebras is given by the theory of support varieties, as introduced \mbox{in \cite{SnashallSolberg}}. The support varieties associated to an algebra are defined in terms of the action of the Hochschild cohomology ring on the $\Ext$-algebra of modules, and these varieties encode important homological and representation theoretical behaviour \cite{Buchweitz,,EHTSS,ErdmannSolberg,FeldvossWitherspoon,SolbergSurvey}. Understanding the support varieties of an algebra can be particularly useful for algebras of wild representation type, i.e.\ algebras where the indecomposable modules cannot be parametrized in a nice way; see \mbox{e.g.\ \cite{Benson,Drozd,HochschildWitherspoon}}.

To compute Hochschild cohomology explicitly is usually a highly technical and difficult task. This problem has attracted significant attention, and important advances have been made in recent years; see e.g.\ \cites{BerghErdmann,skewGentle,BriggsWitherspoon,PreProj,GaticaRedondo,GreenSnashallSolberg,Annulus,gradedGentle,QCIntOpper,HigherAuslander}. Of particular relevance for the present work, the Hochschild cohomology of a gentle algebra is explicitly computed in \cite{ArticlicleHHgentle}. The overall goal of this paper is to extend these results to the much bigger class of almost gentle algebras.

The notion of an almost gentle algebra is introduced in \cite{almostGentle} as a generalization of the well-studied class of gentle algebras \cite{AmiotPlamondonSchroll,AssemBrustleMfl,AssemSkow,AG,BCS,LekiliPolishchuk,OPS,SchrollTrExten}. Any almost gentle algebra is special multiserial, as discussed in \cites{GreenSchrollSpM,GreenSchrollQuotients,GreenSchrollSurvey,Schroll}. A finite-dimensional quadratic monomial algebra $A = \Bbbk Q/I$ is called  \emph{almost gentle} if for every arrow $a$ in $Q$, there exists at most one arrow $b$ such that $ab \notin I$ and at most one arrow c such that $ca \notin I$; see \cref{def:ag}. In contrast to the gentle case, where there can be at most two incoming and two outgoing arrows at any vertex, there can be arbitrarily many arrows incident to any vertex in $Q$. This demonstrates that almost gentle algebras form a significantly bigger class than gentle algebras. Moreover, while gentle algebras are of tame representation type \cite{gentleIsTame}, almost gentle algebras are typically wild. 

Hochschild cohomology was originally defined through the bar complex \cite{TheHochchild}. While good for theoretical considerations, the bar complex quickly grows large and is not well-suited for explicit calculations. However, since the bar complex is a projective resolution of an \mbox{algebra $A$} as a module over its enveloping algebra $A^e:=A\otimes_{\Bbbk} A^{\operatorname{op}}$, one may also define Hochschild cohomology as 
$$
\HH^*(A)= \operatorname{Ext}_{A^e}^*(A,A);
$$
see \cref{def:HH}. As a consequence, computations can be made using any projective resolution of $A$ as an $A^e$-module, i.e.\ as an $A$-$A$-bimodule. 

When $A$ is a monomial algebra, the minimal projective bimodule resolution of $A$ is constructed in \cite{bardzell1997alternating}. This complex is known as the \emph{Bardzell resolution}, and its description is particularly nice in the quadratic monomial case; see \Cref{subsection: HH and Bardzell}. Since both gentle and almost gentle algebras are indeed quadratic monomial, we follow the overall approach \mbox{of \cite{ArticlicleHHgentle}} and use the Bardzell resolution to investigate Hochschild cohomology. Compared to the gentle case, the key difficulty in the almost gentle setup is to handle the more intricate combinatorial data resulting from having no restrictions on the quiver of the algebra. In particular, many of our results and proofs differ significantly from their analogues \mbox{in \cite{ArticlicleHHgentle}.} For instance, the description of the basis of $\HH^*(A)$ that we present in our main result relies heavily on the notion of a \emph{relation-isolated} complete cycle; see \cref{def:rel_is}. This distinction is not necessary if $A$ is gentle, since any complete cycle is then automatically relation-isolated. Another point that illustrates the added complexity when passing to the almost gentle setup is that, unlike in the gentle case, there is no bound for the dimension of $\HH^m(A)$ for an almost gentle algebra $A$, as demonstrated in \Cref{ex:not bounded}. 

Our main result is given as \cref{thm:master}, where we describe a complete basis for the Hochschild cohomology of an almost gentle algebra. In doing so, we generalize and extend the results for gentle algebras from \cite{ArticlicleHHgentle} and pass from the tame to the wild side in the tame-wild dichotomy. It is worth noting that the basis we present can be explicitly calculated in terms of the quiver with relations.

As an application, we use our main result to study a question posed by Happel in \cite{HapQ}, namely whether an algebra with finite-dimensional Hochschild cohomology has finite global dimension. This question has inspired extensive research activity on the interplay between Hochschild (co)homology and homological dimensions; see e.g.\ \cite{BerghErdmann,BerghMadsen,HapHan,Han,ParkerSnashall,SSAV}. Although the answer to Happel's question is negative in general, as first shown in \cite{HappQAnswer},  the statement nevertheless holds in many cases, like for commutative algebras \cite{AvramovIyengar} and truncated path algebras \cite{Locateli,XHJ}. We provide an affirmative answer to Happel's question for the class of almost gentle algebras; see \Cref{corr3}. As another application, we use our main result to describe a basis for the Hochschild cohomology of a radical square zero algebra, recovering the formulas for the dimension in each degree given in \cite{RdSqZ}.

\subsection*{Structure of the paper}
We start the paper with \Cref{chap:background}, giving an introduction to Hochschild cohomology and the Bardzell resolution, before moving on to the definition of an almost gentle algebra along with some graph-theoretical notions that will be useful later. In \Cref{chap:comp}, we turn to the task of describing a basis for the Hochschild cohomology of an almost gentle algebra. In \Cref{thm:HH0}, \Cref{thm:HH1}, and \Cref{thm:HHm}, we present bases of the zeroth, first and degree $m\geq2$ Hochschild cohomology groups, respectively. These results are combined into the main result of the paper, \Cref{thm:master}, where a complete basis is described. We finish the paper by giving several applications of our main result, including a positive answer to Happel's question for almost gentle algebras, as well as a description of a basis for Hochschild cohomology for radical square zero algebras; see \Cref{sec: applications}.

\subsection*{Conventions and notation}
Let $\Bbbk$ be a field. Throughout this paper, we consider a \mbox{$\Bbbk$-algebra} $A=\Bbbk Q/I$, where $Q$ is a quiver and $I\subseteq\Bbbk Q$ is an admissible ideal. We assume any quiver $Q$ to be finite and connected, unless otherwise specified. The set of vertices (resp.\ arrows) in $Q$ is denoted by $Q_0$ (resp.\ $Q_1$). The source and target of an arrow $a \in Q_1$ are denoted by $s(a)$ and $t(a)$, respectively. Given two arrows $a$ and $b$ in a quiver satisfying $t(a)=s(b)$, we denote their concatenation by $ba$. We consider left modules unless otherwise specified. We use the notation $\N = \{1,2,3,\dots\}$ and $\N_0=\{0,1,2,\dots\}$.

\section{Background and preliminaries}\label{chap:background}
This section provides an overview of the background material that is required in the rest of the paper. We start by introducing Hochschild cohomology and the Bardzell resolution in \Cref{subsection: HH and Bardzell}, before defining gentle and almost gentle algebras in \Cref{sec:ag}. Finally, in \Cref{sec:graph_thry} we recall some useful notions from graph theory.

\subsection{Hochschild cohomology and the Bardzell resolution}\label{subsection: HH and Bardzell}

In this section, we give a brief introduction to Hochschild cohomology. Our focus is on the Bardzell resolution, which is a key tool in the proofs in this paper. For a more thorough introduction to Hochschild cohomology, the reader is referred \mbox{to \cite{HochschildWitherspoon}.}

In \cite{TheHochchild} the Hochschild cohomology of an algebra $A$ is introduced as the cohomology of the complex obtained by applying Hom$_{A^e}(-, A)$ to the so-called bar complex. Here, $A^e:=A\otimes_{\Bbbk} A^{\operatorname{op}}$ is the enveloping algebra of $A$. Since the bar complex is a projective resolution of $A$ as an $A^e$-module, one may also define Hochschild cohomology through $\Ext$ as follows. 

\begin{definition}\label{def:HH}
For $m\in \N_0$, the \emph{$m$-th Hochschild cohomology} of $A$ is 
$$
\HH^m(A)= \Ext_{A^e}^m(A,A).
$$
The \emph{Hochschild cohomology} of $A$ is
$$
\HH^*(A) = \bigoplus_{m\geq 0 } \HH^m(A).
$$
\end{definition}

The bar complex is not a minimal projective resolution and is often poorly suited for explicit computations. However, while the bar complex can be cumbersome to work with, it is in many cases good for theory. Through the bar complex, one can, for instance, conclude that $\HH^0(A)$ is the center of $A$, $\HH^1(A)$ coincides with the outer derivations of $A$ and that $\HH^2(A)$ classifies the so-called infinitesimal deformations of $A$; see e.g.\ \cite[Section~1.2]{HochschildWitherspoon}.

An immediate consequence of Hochschild cohomology being defined through $\Ext$ is that any projective resolution of $A$ over $A^e$ can be used in computations. When $A$ is monomial, its minimal projective $A^e$-module resolution is constructed in \cite{bardzell1997alternating}. This complex is referred to as the Bardzell resolution. Although the Bardzell resolution can be constructed for any monomial algebra, it has a particularly manageable form when we restrict to the quadratic monomial case. This makes it well-suited for studying the Hochschild cohomology of gentle and almost gentle algebras, which are quadratic monomial by definition; see \Cref{sec:ag}. 

We present the construction of the Bardzell resolution as in \cite{ArticlicleHHgentle}; see also \cite{bardzell1997alternating,RR}. For this, let $Q$ be a quiver and $R$ a set of length $2$ paths in $Q$. Let $I$ be the ideal generated by $R$ and assume that $I$ is admissible. Then $A=\Bbbk Q/I$ is a quadratic monomial algebra. We denote the vector space spanned by a set of paths $P$ in $Q$ by $\Bbbk P$. For the paths of length zero, this \mbox{is $\Bbbk Q_0$}. We consider $\Bbbk P$ as a $\Bbbk Q_0$-bimodule in the natural way. 
 
Let $\Gamma$ be the set of paths in $Q$ satisfying that every subpath of length $2$ is in $R$. We write $\Gamma_m $ for the subset of $\Gamma$ consisting of paths of length $m$. Notice that $\Gamma_0 = Q_0$, $\Gamma_1=Q_1$ and $\Gamma_2 = R$. We consider $\Bbbk\Gamma_m$ as a $\Bbbk Q_0$-bimodule, which allows us to define the Bardzell resolution as follows. 

\begin{definition}\label{def:bardz}
    The \emph{Bardzell resolution} $\Gamma(A)$ of a quadratic monomial algebra \mbox{$A=\Bbbk Q/I$} is given as 
\[\begin{tikzcd}[row sep=2.5em, column sep=2.5em]
	\cdots & A\otimes_{\Bbbk Q_0}\Bbbk\Gamma_m\otimes_{\Bbbk Q_0} A  & \cdots & A\otimes_{\Bbbk Q_0}\Bbbk\Gamma_{0}\otimes_{\Bbbk Q_0} A & 0,
	\arrow["{\Delta_{m+1}}", from=1-1, to=1-2]
	\arrow["{\Delta_{m}}", from=1-2, to=1-3]
	\arrow["{\Delta_1}", from=1-3, to=1-4]
	\arrow[from=1-4, to=1-5]
\end{tikzcd}\]
   with $\Gamma_m(A) = A\otimes_{\Bbbk Q_0}\Bbbk\Gamma_m\otimes_{\Bbbk Q_0} A$ in degree $m$. The differentials are defined as
    \begin{align*}
        &\Delta_m(1\otimes a_m a_{m-1}\dots a_1\otimes1) =  a_m\otimes a_{m-1}\dots a_1\otimes1 + (-1)^m1\otimes  a_m\dots a_{2} \otimes  a_1
    \end{align*}
    for $ a_i\in Q_1$ such that $ a_m a_{m-1}\dots a_1\in\Gamma_m$. 
\end{definition}

It follows from the existence of the contracting homotopy defined in \cite{skoldberg2008contracting} that the Bardzell resolution $\Gamma(A)$ of a quadratic monomial algebra $A$ is indeed a projective resolution of $A$ over $A^e$.

\subsection{Gentle and almost gentle algebras}\label{sec:ag} 

The class of almost gentle algebras is introduced in \cite{almostGentle} as a generalization of gentle algebras. In this section, we define gentle and almost gentle algebras and provide examples illustrating the differences between the two notions. We start by recalling the definition of a gentle algebra. 

\begin{definition}
An algebra $A$ is gentle if it admits a presentation $A = \Bbbk Q/I$ for some quiver $Q$ and admissible ideal $I \subseteq \Bbbk Q$ such that:
\begin{enumerate}[
  label=\textbf{(G\arabic*)},
  ref=(G\arabic*),
  start = 0,
  leftmargin=*,      
  itemsep=0.3em
]
\item\label{G0} For any vertex $i \in Q_0$, there are at most two arrows starting at $i$ and at most two arrows ending at $i$;
  \item The ideal $I$ is generated by paths of length $2$;
  \item For any arrow $c\in Q_1 $, there is at most one arrow $b\in Q_1$ with $t(c)=s(b)$ such that $bc\notin I$ and at most one arrow $a\in Q_1$ with $t(a)=s(c)$ such that $ca\notin I$;
  \item \label{G3} For any arrow $c\in Q_1$, there is at most one arrow $b\in Q_1$ with $t(c)=s(b)$ such that $bc\in I$ and at most one arrow $a\in Q_1$ with $t(a)=s(c)$ such that $ca\in I$.
\end{enumerate}
\end{definition}

The definition of an almost gentle algebra is obtained by relaxing the restrictions for gentle algebras by removing \ref{G0} and \ref{G3}. 

\begin{definition}\label{def:ag}\textnormal{\cite[Definition~2.1]{almostGentle}}
An algebra $A$ is almost gentle if it admits a presentation $A = \Bbbk Q/I$ for some quiver $Q$ and admissible ideal $I \subseteq \Bbbk Q$ such that:

\begin{enumerate}[
  label=\textbf{(G\arabic*)},
  ref=(G\arabic*),
  leftmargin=*,      
  itemsep=0.3em
]
  \item\label{G1} The ideal $I$ is generated by paths of length $2$;
  \item\label{G2} For any arrow $c\in Q_1 $, there is at most one arrow $b\in Q_1$ with $t(c)=s(b)$ such that $bc\notin I$ and at most one arrow $a\in Q_1$ with $t(a)=s(c)$ such that $ca\notin I$.
\end{enumerate}
\end{definition}

Note that whenever we say that an algebra $A = \Bbbk Q/I$ is almost gentle, we mean that $\Bbbk Q/I$ is the presentation indicated in the definition above, i.e.\ that this presentation satisfies \ref{G1} and \ref{G2}.

It follows directly from the definition that any gentle algebra is almost gentle. It should moreover be noted that \ref{G1} and \ref{G2} put no restrictions on the quiver $Q$, meaning that any quiver can yield an almost gentle algebra given that there are enough quadratic relations. Because of this, the class of almost gentle algebras is much bigger than that of gentle algebras. In particular, almost gentle algebras are generally of wild representation type, whereas gentle algebras are always tame \cite{gentleIsTame}; see \Cref{ex:g_vs_ag_wild} below. 

\begin{remark}\label{rem: not_locally_gentle}
    In \cite{ArticlicleHHgentle} gentle algebras are defined slightly differently than above, by allowing the ideal $I$ to not be admissible. Importantly, this means that a gentle algebra in \cite{ArticlicleHHgentle} is not required to be finite-dimensional, i.e.\ they consider what is often known as \emph{locally gentle algebras}. Following \cite{almostGentle}, we take finite-dimensionality as part of the definition of a gentle and an almost gentle algebra. However, it should be noted that if one extends \Cref{def:ag} by not requiring $I$ to be admissible, we believe that it is possible to generalize the results in \cite{ArticlicleHHgentle} to this broader setup. Nevertheless, in this paper, we only consider the finite-dimensional case. 
\end{remark}

We end the section with three examples illustrating the differences between gentle and almost gentle algebras.

\begin{example}\label{ex:g_vs_ag}
    Consider the quiver $Q$ presented twice below:
\[\begin{tikzcd}[row sep=1.6em, column sep=1.6em]
	1 && 3 &&& 1 && 3 & \\
	& 2 && 4 &&& 2 && 4 \\
	6 && 5 &&& 6 && 5
	\arrow[""{name=0, anchor=center, inner sep=0}, "a", from=1-1, to=2-2]
	\arrow[""{name=1, anchor=center, inner sep=0}, "c", from=1-3, to=2-4]
	\arrow[""{name=2, anchor=center, inner sep=0}, "a", from=1-6, to=2-7]
	\arrow[""{name=3, anchor=center, inner sep=0}, "c", from=1-8, to=2-9]
	\arrow[""{name=4, anchor=center, inner sep=0}, "b", from=2-2, to=1-3]
	\arrow[""{name=5, anchor=center, inner sep=0}, "f", from=2-2, to=3-1]
	\arrow[""{name=6, anchor=center, inner sep=0}, "d", from=2-4, to=3-3]
	\arrow[""{name=7, anchor=center, inner sep=0}, "b", from=2-7, to=1-8]
	\arrow[""{name=8, anchor=center, inner sep=0}, "f", from=2-7, to=3-6]
	\arrow[""{name=9, anchor=center, inner sep=0}, "d", from=2-9, to=3-8]
	\arrow[""{name=10, anchor=center, inner sep=0}, "e", from=3-3, to=2-2]
	\arrow[""{name=11, anchor=center, inner sep=0}, "e", from=3-8, to=2-7]
	\arrow[""{name=0a, anchor=center, inner sep=0, pos=0.7}, phantom, from=1-1, to=2-2]
	\arrow[""{name=4a, anchor=center, inner sep=0, pos=0.3}, phantom, from=2-2, to=1-3]
	\arrow[""{name=4b, anchor=center, inner sep=0, pos=0.7}, phantom, from=2-2, to=1-3]
	\arrow[""{name=1a, anchor=center, inner sep=0, pos=0.7}, phantom, from=1-3, to=2-4]
	\arrow[""{name=1b, anchor=center, inner sep=0, pos=0.3}, phantom, from=1-3, to=2-4]
	\arrow[""{name=5a, anchor=center, inner sep=0, pos=0.3}, phantom, from=2-2, to=3-1]
	\arrow[""{name=6a, anchor=center, inner sep=0, pos=0.3}, phantom, from=2-4, to=3-3]
	\arrow[""{name=6b, anchor=center, inner sep=0, pos=0.7}, phantom, from=2-4, to=3-3]
	\arrow[""{name=10a, anchor=center, inner sep=0, pos=0.3}, phantom, from=3-3, to=2-2]
	\arrow[""{name=10b, anchor=center, inner sep=0, pos=0.7}, phantom, from=3-3, to=2-2]
	\arrow[""{name=2a, anchor=center, inner sep=0, pos=0.7}, phantom, from=1-6, to=2-7]
	\arrow[""{name=7a, anchor=center, inner sep=0, pos=0.3}, phantom, from=2-7, to=1-8]
	\arrow[""{name=7b, anchor=center, inner sep=0, pos=0.7}, phantom, from=2-7, to=1-8]
	\arrow[""{name=3a, anchor=center, inner sep=0, pos=0.7}, phantom, from=1-8, to=2-9]
	\arrow[""{name=3b, anchor=center, inner sep=0, pos=0.3}, phantom, from=1-8, to=2-9]
	\arrow[""{name=8a, anchor=center, inner sep=0, pos=0.3}, phantom, from=2-7, to=3-6]
	\arrow[""{name=9a, anchor=center, inner sep=0, pos=0.3}, phantom, from=2-9, to=3-8]
	\arrow[""{name=9b, anchor=center, inner sep=0, pos=0.7}, phantom, from=2-9, to=3-8]
	\arrow[""{name=11a, anchor=center, inner sep=0, pos=0.3}, phantom, from=3-8, to=2-7]
	\arrow[""{name=11b, anchor=center, inner sep=0, pos=0.7}, phantom, from=3-8, to=2-7]
	\arrow[color={rgb,255:red,214;green,92;blue,92}, curve={height=-7.5pt}, dashed, no head, from=0a, to=4a]
	\arrow[color={rgb,255:red,214;green,92;blue,92}, curve={height=7.5pt}, dashed, no head, from=1a, to=6a]
	\arrow[color={rgb,255:red,214;green,92;blue,92}, curve={height=-7.5pt}, dashed, no head, from=2a, to=7a]
	\arrow[color={rgb,255:red,214;green,92;blue,92}, curve={height=7.5pt}, dashed, no head, from=3a, to=9a]
	\arrow[color={rgb,255:red,214;green,92;blue,92}, curve={height=7.5pt}, dashed, no head, from=5a, to=10b]
	\arrow[color={rgb,255:red,214;green,92;blue,92}, curve={height=7.5pt}, dashed, no head, from=4b, to=1b]
	\arrow[color={rgb,255:red,214;green,92;blue,92}, curve={height=7.5pt}, dashed, no head, from=6b, to=10a]
	\arrow[color={rgb,255:red,214;green,92;blue,92}, curve={height=7.5pt}, dashed, no head, from=8a, to=11b]
	\arrow[color={rgb,255:red,214;green,92;blue,92}, curve={height=7.5pt}, dashed, no head, from=7b, to=3b]
	\arrow[color={rgb,255:red,214;green,92;blue,92}, curve={height=7.5pt}, dashed, no head, from=9b, to=11a]
	\arrow[color={rgb,255:red,214;green,92;blue,92}, curve={height=7.5pt}, dashed, no head, from=10b, to=4a]
\end{tikzcd}\]

Let $I_A=\langle ba,cb,dc,ed,be,fe\rangle$ and $I_B=\langle ba,cb,dc,ed,fe\rangle$ denote the ideals generated by the quadratic relations indicated by the red dashed lines in the leftmost and rightmost quivers, respectively. Both the algebras $A=\Bbbk Q/I_A$ and $B=\Bbbk Q/I_B$ are almost gentle. Moreover, the algebra $B$ is gentle, whereas $A$ is not due to \ref{G3}.
\end{example}

In the above example, a change of relations is enough to change whether the algebra in question is gentle or just almost gentle. We now turn to an example where this is not the case.

\begin{example}\label{ex:g_vs_ag_8}    
Denote the quiver below by $Q$, and let the green dashed lines represent the only quadratic arrow compositions that are not relations: 

\vspace{-0.5em}
\[\begin{tikzcd}[row sep=1.5em, column sep=1.8em]
	& 3 & \\
	2 && 4 \\
	9 & 1 & 8 \\
	5 && 7 \\
	& 6
	\arrow["c", from=1-2, to=2-3]
	\arrow["b", from=2-1, to=1-2]
	\arrow["d", from=2-3, to=3-2]
	\arrow["a", from=3-2, to=2-1]
	\arrow[""{name=0, anchor=center, inner sep=0}, "l", from=3-2, to=3-1]
	\arrow[""{name=1, anchor=center, inner sep=0}, "e", from=3-2, to=4-1]
	\arrow[""{name=2, anchor=center, inner sep=0}, "k", from=3-3, to=3-2]
	\arrow["f", from=4-1, to=5-2]
	\arrow[""{name=3, anchor=center, inner sep=0}, "h", from=4-3, to=3-2]
	\arrow["g", from=5-2, to=4-3]
	\arrow[""{name=0a, anchor=center, inner sep=0, pos=0.3}, phantom, from=3-2, to=3-1]
	\arrow[""{name=1a, anchor=center, inner sep=0, pos=0.3}, phantom, from=3-2, to=4-1]
	\arrow[""{name=2a, anchor=center, inner sep=0, pos=0.7}, phantom, from=3-3, to=3-2]
	\arrow[""{name=3a, anchor=center, inner sep=0, pos=0.7}, phantom, from=4-3, to=3-2]
	\arrow[draw={rgb,255:red,92;green,214;blue,92}, curve={height=7.5pt}, dashed, no head, from=1a, to=3a]
	\arrow[draw={rgb,255:red,92;green,214;blue,92}, curve={height=-7.5pt}, dashed, no head, from=0a, to=2a]
\end{tikzcd}\]

In other words, we let the ideal $I = \langle ba,cb,dc,ad,ed,fe,gf,hg,ah,lh,ld,ak,ek\rangle$ be generated by all paths of length $2$ that are not indicated by dashed green lines. The algebra ${A=}\Bbbk Q/I$ is almost gentle, but not gentle. Note that the quiver $Q$ does not satisfy \ref{G0}. Hence, there is no possible change of relations that would yield a gentle algebra.
\end{example}

In the final example of this section, we look at a classic example of an algebra of wild representation type.

\begin{example}\label{ex:g_vs_ag_wild}
    Let $Q$ denote the quiver
    \vspace{-0.3em}
\[\begin{tikzcd}[row sep=1em, column sep=2.5em]
	1 && 2
	\arrow["b", from=1-1, to=1-3]
	\arrow["a", shift left=3, curve={height=-10pt}, from=1-1, to=1-3]
	\arrow["c", shift right=3, curve={height=10pt}, from=1-1, to=1-3]
\end{tikzcd}\]
and consider its path algebra $A=\Bbbk Q$. This algebra is almost gentle as it trivially satisfies both \ref{G1} and \ref{G2}. 
\end{example}

\subsection{Notions from graph theory}\label{sec:graph_thry}

When computing the first Hochschild cohomology group of an almost gentle algebra in \Cref{chap:comp}, we make use of some terminology from graph theory. The necessary notions are recalled in this section, following \cite{LieHH1}.

Throughout this section, let $Q$ be a quiver. We let $G_Q$ denote the unoriented graph obtained from $Q$ by forgetting the orientation of each arrow. This is illustrated in the example below, where we revisit the quiver from \Cref{ex:g_vs_ag}.

\begin{example}\label{ex:graph}
Let $Q$ be the quiver presented on the left-hand side below:
\[\begin{tikzcd}[row sep=1.6em, column sep=1.6em]
	1 && 3 &&& 1 && 3 & \\
	& 2 && 4 &&& 2 && 4 \\
	6 && 5 &&& 6 && 5
	\arrow["a", from=1-1, to=2-2]
	\arrow["c", from=1-3, to=2-4]
	\arrow["a", no head, from=1-6, to=2-7]
	\arrow["c", no head, from=1-8, to=2-9]
	\arrow["b", from=2-2, to=1-3]
	\arrow["f", from=2-2, to=3-1]
	\arrow["d", from=2-4, to=3-3]
	\arrow["b", no head, from=2-7, to=1-8]
	\arrow["f", no head, from=2-7, to=3-6]
	\arrow["d", no head, from=2-9, to=3-8]
	\arrow["e", from=3-3, to=2-2]
	\arrow["e", no head, from=3-8, to=2-7]
\end{tikzcd}\]
On the right-hand side, we see the unoriented graph $G_Q$. For convenience, we let the names of the edges in $G_Q$ coincide with the corresponding arrows in $Q$.
\end{example}

Given a vertex $i$ in $Q$, we let its \emph{valency}, denoted by $\operatorname{val}(i)$, be the number of half edges incident to $i$ in $G_Q$. In other words, $\operatorname{val}(i)$ is the sum of the number of arrows going into and out of the vertex $i$ in $Q$. If there are no cycles in $G_Q$, then $G_Q$ is called \emph{acyclic.} A \emph{simple cycle} in $G_Q$ is a cycle in which each vertex appears only once. 

Throughout this paper, we identify any subgraph of $G_Q$ with its corresponding subquiver of $Q$. We refer to a connected, unoriented, acyclic graph as a \emph{tree}. A \emph{spanning tree} $T$ of~$Q$ is a minimal connected subgraph of $G_Q$ that contains every vertex of $G_Q$. Note that a spanning tree is acyclic by the minimality requirement, and it is hence a tree. Adding any edge from $G_Q$ which is not already in the spanning tree creates a cycle. The number of edges in a spanning tree of a connected quiver $Q$ is equal to $\vert Q_0\vert -1$. Thus, there are $\vert Q_1\vert -\vert Q_0 \vert +1$ arrows in $Q$ which do not correspond to an edge in $T$, and each of these contributes a simple cycle in $G_Q$. 

In the following definition, we use $G_Q$ to define subquivers of $Q$. When specifying which arrows are included in a subquiver, we implicitly mean that any vertex incident to one of the chosen arrows is also included. Note that although any quiver $Q$ in this paper is assumed to be connected, the subquivers $H$, $S$ and $F$ introduced below may be disconnected.

\begin{definition}\label{def:HSF}
    Let $Q$ be a quiver.
    \begin{enumerate}[label=(\roman*), ref=\textit{(\roman*)}] 
      \item The \emph{heart} $H$ of $Q$ is the subquiver given as the union of all simple cycles in $G_Q$.
      \item The \emph{skeleton} $S$ of $Q$ is the minimal subquiver connecting $H$.
      \item A branch $f$ of $Q$ is a maximal connected subquiver such that none of its arrows are in either $S$ or $H$. We let $F $ denote the union of all branches in $Q$.
\end{enumerate}
\end{definition}

Together, these three subquivers cover all arrows in $Q$, meaning that the disjoint union \mbox{$H_1\sqcup S_1\sqcup F_1=Q_1$}. By definition, the subquivers $H$, $S$ and $F$ have no arrows in common. Observe as well that for a branch $f$ of $Q$, the underlying unoriented graph $G_f$ is a tree. We now illustrate the definition above in an explicit example. 

\begin{example}
    Below we present a quiver $Q$, its heart $H$, its skeleton $S$ and the union of its branches $F$:  
{\fontsize{10pt}{12pt}\selectfont
\[\begin{tikzcd}[row sep=1.5em, column sep=1.5em]
	& 1 &&& 4 && 8 && 10 & \\
	{Q:} && 2 & 3 && 6 & 7 & 9 && 12 \\
	&&&& 5 &&&& 11 \\
	&&&& 4 &&&& 10 \\
	{H:} &&& 3 && 6 && 9 && 12 \\
	&&&& 5 &&&& 11 \\
	{S:} &&&&& 6 & 7 & 9 \\
	& 1 &&&&& 8 \\
	{F:} && 2 & 3 &&& 7
	\arrow["a"', from=1-2, to=2-3]
	\arrow["d", from=1-5, to=2-6]
	\arrow["k", from=1-9, to=2-10]
	\arrow["c", from=2-4, to=1-5]
	\arrow["b", from=2-4, to=2-3]
	\arrow["e"', from=2-4, to=3-5]
	\arrow["g", from=2-6, to=2-7]
	\arrow["h"', from=2-7, to=1-7]
	\arrow["i", from=2-7, to=2-8]
	\arrow["j", from=2-8, to=1-9]
	\arrow["l"', from=2-8, to=3-9]
	\arrow["f"', from=3-5, to=2-6]
	\arrow["m"', from=3-9, to=2-10]
	\arrow["d", from=4-5, to=5-6]
	\arrow["k", from=4-9, to=5-10]
	\arrow["c", from=5-4, to=4-5]
	\arrow["e"', from=5-4, to=6-5]
	\arrow["j", from=5-8, to=4-9]
	\arrow["l"', from=5-8, to=6-9]
	\arrow["f"', from=6-5, to=5-6]
	\arrow["m"', from=6-9, to=5-10]
	\arrow["g", from=7-6, to=7-7]
	\arrow["i", from=7-7, to=7-8]
	\arrow["a"', from=8-2, to=9-3]
	\arrow["b", from=9-4, to=9-3]
	\arrow["h"', from=9-7, to=8-7]
\end{tikzcd}\]
}
\end{example}

\section{Hochschild cohomology of almost gentle algebras}\label{chap:comp}
In this section, we present a basis for the Hochschild cohomology of an almost gentle algebra $A$. The main result is \Cref{thm:master}, where a complete basis of $\HH^*(A)$ is described. To prove this result, we introduce a complex that is isomorphic to $\Hom_{A^e}(-, A)$ applied to the Bardzell resolution. This is done in \Cref{sec:setup}, along with the introduction of necessary terminology. In \Cref{sec:lower} and \Cref{sec:higher} we use this complex to find bases of the lower and higher Hochschild cohomology groups, respectively. These are combined into the main result of the paper in \Cref{sec:master}, before we discuss some applications in \Cref{sec: applications}.

\subsection{Setup and definitions} \label{sec:setup}

In this section, we introduce the framework that is used throughout the rest of the paper. We here follow the constructions and definitions from \cite[Section~3]{ArticlicleHHgentle}. Note that although the notions introduced below could be defined more generally, we use the notation of the Bardzell resolution for convenience.

Consider a quiver $Q$. Throughout this section, we let $I$ be the ideal of $\Bbbk Q$ generated by a set of paths $R$ such that $A=\Bbbk Q/I$ is a quadratic monomial algebra. Let $\mathcal{B}$ denote the set consisting of all paths in $Q$ with no subpaths in $R$, and note that $\B$ is a basis of $A$. Recall that $\Gamma$ is the set of paths in $Q$ for which all subpaths of length $2$ are in $R$. \mbox{A path} in $\Gamma$ is \emph{$\Gamma$-maximal} if it is not a proper subpath of another path in $\Gamma$. The notion of \emph{$\B$-maximality} is defined analogously.  

We say that two paths $p$ and $q$ in $ Q$ are \emph{parallel} if $s(p)=s(q)$ and $t(p)=t(q)$. We then write $p\parallel q$. Let $\Gamma\parallel \mathcal{B}$ denote the subset of the cartesian product $\Gamma\times \mathcal{B}$, such that every pair $(\gamma,\alpha)\in \Gamma\parallel \mathcal{B}$ consists of two parallel paths. In other words, we set
$${\Gamma\parallel \mathcal{B}=\{(\gamma,\alpha)\in\Gamma\times\B\mid\gamma\parallel\alpha\}}.$$
Recall that $\Gamma_m$ denotes the subset of $\Gamma$ consisting of all paths of length $m$. If $A = \Bbbk Q/I$ is almost gentle, then we can immediately notice the following useful property for a pair $(\gamma,\alpha)$ \mbox{in $\Gamma\parallel\B$}.

\begin{remark}\label{rem:only_one_arrow} Assume that $A=\Bbbk Q/I$ is almost gentle. Let $m\in \N_0$ and consider a pair $(\gamma, \alpha)\in\Gamma_m\parallel \B$. If $\alpha$ is of positive length, then there exists at most one arrow $b$ such that $(b\gamma, b\alpha)\in\Gamma_{m+1}\parallel\B$ and at most one arrow $a$ such that $(\gamma a, \alpha a)\in\Gamma_{m+1}\parallel\B$. This follows immediately from \ref{G2}. 
\end{remark}

Let $\Bbbk (\Gamma\parallel\B)$ be the $\Bbbk$-vector space with $\Gamma\parallel\B$ as a basis. We can consider $\Bbbk (\Gamma\parallel\B)$ as a complex as follows.

\begin{definition}
\label{def:para_comp} 
    Let $\Bbbk(\Gamma\parallel\B)$ denote the sequence
\[\begin{tikzcd}[row sep=2.5em, column sep=2.5em]
	0 & \Bbbk(\Gamma_0\parallel \B) 
    & \cdots & \Bbbk(\Gamma_m\parallel\B) & \Bbbk(\Gamma_{m+1}\parallel \B) & \cdots
	\arrow[from=1-1, to=1-2]
	\arrow["{d^0}", from=1-2, to=1-3]
	\arrow["{d^{m-1}}",from=1-3, to=1-4]
	\arrow["{d^m}", from=1-4, to=1-5]
	\arrow["{d^{m+1}}",from=1-5, to=1-6]
\end{tikzcd}\]
    with maps $d^m\colon \Bbbk(\Gamma_m\parallel\B)\longrightarrow\Bbbk(\Gamma_{m+1}\parallel\B) $ given by
    $$
        d^m(\gamma, \alpha) = \sum_{\substack{b\in Q_1,\\ (b\gamma, b\alpha)\in \Bbbk(\Gamma_{m+1}\parallel\B)}} (b\gamma, b\alpha) - (-1)^m \sum_{\substack{a\in Q_1,\\(\gamma a, \alpha a)\in \Bbbk(\Gamma_{m+1}\parallel\B)}}(\gamma a, \alpha a),
    $$
    for $(\gamma,\alpha)\in \Gamma_m\parallel\B$.    
\end{definition}

The sequence defined above is a complex. This can be seen through a direct computation, but we instead refer to the stronger statement that the sequence is isomorphic to the complex obtained by applying $\Hom_{A^e}(-, A)$ to the Bardzell resolution $\Gamma(A)$. We do not include all the details of the proof in this paper, as the computations are straightforward but tedious. However, we include a sketch of the proof for the reader's convenience, and refer to \cite[Proposition~3.1]{ArticlicleHHgentle} and \cite[Proposition~2.2.1.8]{thesisComplex}.

\begin{proposition}\textnormal{\cite[Proposition~2.2.1.8]{thesisComplex}}
    The complex $\Bbbk(\Gamma\parallel\B)$ introduced in \Cref{def:para_comp} is isomorphic to $\Hom_{A^e}(\Gamma(A), A) $. 
\end{proposition}
\begin{proof}[Sketch of proof]
    We describe the isomorphisms making the statement hold. For $m\in \N_0$, let \mbox{$\phi_m\colon \Bbbk(\Gamma_m\parallel\B) \longrightarrow \Hom_{A^e}(\Gamma_m(A), A) $} be defined by
    $$\phi_m(\gamma, \alpha)(1\otimes \hat{\gamma}\otimes 1) = \begin{cases}
        \alpha &\text{if } \hat{\gamma}=\gamma\\
        0 & \text{otherwise.}
    \end{cases}$$
    This induces an isomorphism of complexes $\phi \colon \Bbbk(\Gamma\parallel\B) \longrightarrow \Hom_{A^e}(\Gamma(A), A)$.
\end{proof}

We now introduce some useful terminology for the complex $\Bbbk(\Gamma\parallel \mathcal{B})$. Let $\lvert p\rvert$ denote the length of a path $p$ in $Q$. Given a pair $(\gamma,\alpha)\in \Gamma\parallel \mathcal{B}$, we define the \emph{weight} of the pair to be \mbox{$\lvert \alpha\rvert - \lvert \gamma\rvert$.} By the \emph{rank} of an element  $u\in\Bbbk (\Gamma\parallel \mathcal{B})$, we mean the number of basis elements in $\Gamma\parallel \mathcal{B}$ that occur with non-zero coefficient in the unique expression of $u$ as a linear combination of basis elements. We say that $u$ is \emph{weight-homogeneous} if all basis elements appearing in $u$ have the same weight. In this case, we refer to the weight of these basis elements as the weight of $u$.
Two elements $u,v \in \Bbbk(\Gamma\parallel \mathcal{B})$ are \emph{disjoint} if no single basis element has a non-zero coefficient in both $u$ and $v$. 

Recall that a cocycle (resp.\ a coboundary) is an element in the kernel (resp.\ image) of the differential of a complex. Throughout the remainder of the paper, when{ever} we consider a cocycle or a coboundary without specifying the complex, we always mean the one given in \Cref{def:para_comp}. We say that a non-zero cocycle is \emph{irreducible} if it is not a sum of two non-zero disjoint cocycles. We now illustrate the concepts introduced above for the algebra in \Cref{ex:g_vs_ag}.

\begin{example}\label{ex:terminoligy}
Let $Q$ be the quiver
\[\begin{tikzcd}[row sep=2em, column sep=2em]
	1 && 3 \\
	& 2 && 4 \\
	6 && 5
	\arrow[""{name=0, anchor=center, inner sep=0}, "a", from=1-1, to=2-2]
	\arrow[""{name=1, anchor=center, inner sep=0}, "c", from=1-3, to=2-4]
	\arrow[""{name=4, anchor=center, inner sep=0}, "b", from=2-2, to=1-3]
	\arrow[""{name=5, anchor=center, inner sep=0}, "f", from=2-2, to=3-1]
	\arrow[""{name=6, anchor=center, inner sep=0}, "d", from=2-4, to=3-3]
	\arrow[""{name=10, anchor=center, inner sep=0}, "e", from=3-3, to=2-2]
	\arrow[""{name=0a, anchor=center, inner sep=0, pos=0.7}, phantom, from=1-1, to=2-2]
	\arrow[""{name=4a, anchor=center, inner sep=0, pos=0.3}, phantom, from=2-2, to=1-3]
	\arrow[""{name=4b, anchor=center, inner sep=0, pos=0.7}, phantom, from=2-2, to=1-3]
	\arrow[""{name=1a, anchor=center, inner sep=0, pos=0.7}, phantom, from=1-3, to=2-4]
	\arrow[""{name=1b, anchor=center, inner sep=0, pos=0.3}, phantom, from=1-3, to=2-4]
	\arrow[""{name=5a, anchor=center, inner sep=0, pos=0.3}, phantom, from=2-2, to=3-1]
	\arrow[""{name=6a, anchor=center, inner sep=0, pos=0.3}, phantom, from=2-4, to=3-3]
	\arrow[""{name=6b, anchor=center, inner sep=0, pos=0.7}, phantom, from=2-4, to=3-3]
	\arrow[""{name=10a, anchor=center, inner sep=0, pos=0.3}, phantom, from=3-3, to=2-2]
	\arrow[""{name=10b, anchor=center, inner sep=0, pos=0.7}, phantom, from=3-3, to=2-2]
	\arrow[color={rgb,255:red,214;green,92;blue,92}, curve={height=-7.5pt}, dashed, no head, from=0a, to=4a]
	\arrow[color={rgb,255:red,214;green,92;blue,92}, curve={height=7.5pt}, dashed, no head, from=1a, to=6a]
	\arrow[color={rgb,255:red,214;green,92;blue,92}, curve={height=7.5pt}, dashed, no head, from=5a, to=10b]
	\arrow[color={rgb,255:red,214;green,92;blue,92}, curve={height=7.5pt}, dashed, no head, from=4b, to=1b]
	\arrow[color={rgb,255:red,214;green,92;blue,92}, curve={height=7.5pt}, dashed, no head, from=6b, to=10a]
	\arrow[color={rgb,255:red,214;green,92;blue,92}, curve={height=7.5pt}, dashed, no head, from=10b, to=4a]
\end{tikzcd}\]
 and $I=\langle ba,cb,dc,ed,be,fe\rangle$ the ideal of $\Bbbk Q$ generated by the quadratic relations indicated by the red dashed lines. Consider the element $$u=(Ca,a)-(fC,f)\in\Bbbk(\Gamma_5\parallel\B),$$ where $C = edcb$. Applying the differential to $u$ yields
    $$
        d^5(u) = d^5(Ca,a) - d^5(fC,f) = (fCa,fa) - (fCa,fa) = 0.
    $$
    This shows that $u$ is a cocycle. It is of rank $2$, and is irreducible since neither $(Ca,a)$ nor $(fC,f)$ is a cocycle. Moreover, the weight of both pairs that appear in $u$ is $1-5 =-4$, so $u$ is also weight-homogeneous. 
\end{example}

In the example above, we observed that the irreducible cocycle $u$ is weight-homogeneous. This is, in fact, always the case for any irreducible cocycle.  
\begin{remark}\label{rem:w_homo}
    An irreducible cocycle is necessarily weight-homogeneous, since the differential preserves weight. To see this, note that if any pair that appears in the expression of a cocycle has a different weight than another, there is no way for the result to cancel without being the sum of two disjoint cocycles.
\end{remark}

A path $C $ in $ Q$ is a \emph{cycle} if it is a path of positive length such that $s(C)=t(C)$. Note that any positive integer power of a cycle is itself a cycle. A \emph{primitive cycle} is a cycle that is not a power of any other cycle. We can rotate a cycle as described below, and the result is again a cycle. Given a length $m$ cycle $C=c_m\dots c_1$, we let
$$
\mathrm{rot}(C) = c_{m-1}\dots c_1 c_m.
$$
We define the \emph{period} of $C$ to be the smallest positive integer $p$ such that $\mathrm{rot}^p(C)=C$. If $C$ is primitive, then its period is equal to its length. On the other hand, if $C$ is not primitive, then the period $p$ is necessarily strictly smaller than the length $m$ of $C$, and in fact $p$ \mbox{divides $m$}. If one cycle is equal to a repeated rotation of another, we say that they are \emph{conjugate}. This notion is an equivalence relation, and it allows us to define equivalence classes of cycles, which we call \emph{circuits}. A circuit is \emph{primitive} if the cycles it consists of are primitive, and we say that the \emph{length} of a circuit is the length of its elements. Finally, a cycle $C$ is \emph{complete} if $C^2\in \Gamma$, which also implies that $C\in \Gamma$. Note that for $C^2$ to be in $\Gamma$, there must be a relation between the last and first arrow of $C$. Analogously, a cycle $C$ is called \emph{cocomplete} if $C^2\in \B$. We say that a circuit is \emph{complete} (resp.\ \emph{cocomplete}) if the cycles it consists of are. We illustrate this in an example.

\begin{example}
    Consider the quivers
\[\begin{tikzcd}[row sep=2em, column sep=2em]
	& 2 &&&& 2 & \\
	1 && 3 && 1 && 3 \\
	& 4 &&&& 4
	\arrow[""{name=0, anchor=center, inner sep=0}, "b", from=1-2, to=2-3]
	\arrow[""{name=1, anchor=center, inner sep=0}, "b", from=1-6, to=2-7]
	\arrow[""{name=2, anchor=center, inner sep=0}, "a", from=2-1, to=1-2]
	\arrow[""{name=3, anchor=center, inner sep=0}, "c", from=2-3, to=3-2]
	\arrow[""{name=4, anchor=center, inner sep=0}, "a", from=2-5, to=1-6]
	\arrow[""{name=5, anchor=center, inner sep=0}, "c", from=2-7, to=3-6]
	\arrow[""{name=6, anchor=center, inner sep=0}, "d", from=3-2, to=2-1]
	\arrow[""{name=7, anchor=center, inner sep=0}, "d", from=3-6, to=2-5]
	\arrow[""{name=2a, anchor=center, inner sep=0, pos=0.7}, phantom, from=2-1, to=1-2]
	\arrow[""{name=0a, anchor=center, inner sep=0, pos=0.3}, phantom, from=1-2, to=2-3]
	\arrow[""{name=0b, anchor=center, inner sep=0, pos=0.7}, phantom, from=1-2, to=2-3]
	\arrow[""{name=3a, anchor=center, inner sep=0, pos=0.3}, phantom, from=2-3, to=3-2]
	\arrow[""{name=3b, anchor=center, inner sep=0, pos=0.7}, phantom, from=2-3, to=3-2]
	\arrow[""{name=6a, anchor=center, inner sep=0, pos=0.3}, phantom, from=3-2, to=2-1]
	\arrow[""{name=4a, anchor=center, inner sep=0, pos=0.3}, phantom, from=2-5, to=1-6]
	\arrow[""{name=4b, anchor=center, inner sep=0, pos=0.7}, phantom, from=2-5, to=1-6]
	\arrow[""{name=1a, anchor=center, inner sep=0, pos=0.3}, phantom, from=1-6, to=2-7]
	\arrow[""{name=1b, anchor=center, inner sep=0, pos=0.7}, phantom, from=1-6, to=2-7]
	\arrow[""{name=5a, anchor=center, inner sep=0, pos=0.3}, phantom, from=2-7, to=3-6]
	\arrow[""{name=5b, anchor=center, inner sep=0, pos=0.7}, phantom, from=2-7, to=3-6]
	\arrow[""{name=7a, anchor=center, inner sep=0, pos=0.3}, phantom, from=3-6, to=2-5]
	\arrow[""{name=7b, anchor=center, inner sep=0, pos=0.7}, phantom, from=3-6, to=2-5]
	\arrow[color={rgb,255:red,214;green,92;blue,92}, curve={height=7.5pt}, dashed, no head, from=2a, to=0a]
	\arrow[color={rgb,255:red,214;green,92;blue,92}, curve={height=7.5pt}, dashed, no head, from=0b, to=3a]
	\arrow[color={rgb,255:red,214;green,92;blue,92}, curve={height=7.5pt}, dashed, no head, from=3b, to=6a]
	\arrow[color={rgb,255:red,214;green,92;blue,92}, curve={height=7.5pt}, dashed, no head, from=4b, to=1a]
	\arrow[color={rgb,255:red,214;green,92;blue,92}, curve={height=7.5pt}, dashed, no head, from=1b, to=5a]
	\arrow[color={rgb,255:red,214;green,92;blue,92}, curve={height=7.5pt}, dashed, no head, from=5b, to=7a]
	\arrow[color={rgb,255:red,214;green,92;blue,92}, curve={height=7.5pt}, dashed, no head, from=7b, to=4a]
\end{tikzcd}\]
with relations as indicated by the red dashed arrows. Let $C$ denote the cycle $dcba$. In both cases, we have $C\in \Gamma$. Note that $C^2\notin\Gamma$ in the leftmost case, so $C$ is then not complete. In the rightmost case, however, the cycle is complete. Consider next
\[\begin{tikzcd}[row sep=2em, column sep=2em]
	& 2 &&&& 2 & \\
	1 && 3 && 1 && 3 \\
	& 4 &&&& 4
	\arrow["f", from=1-2, to=2-3]
	\arrow["f", from=1-6, to=2-7]
	\arrow[""{name=0, anchor=center, inner sep=0}, "e", from=2-1, to=1-2]
	\arrow["g", from=2-3, to=3-2]
	\arrow["e", from=2-5, to=1-6]
	\arrow["g", from=2-7, to=3-6]
	\arrow[""{name=1, anchor=center, inner sep=0}, "h", from=3-2, to=2-1]
	\arrow["h", from=3-6, to=2-5]
	\arrow[""{name=1a, anchor=center, inner sep=0, pos=0.7}, phantom, from=3-2, to=2-1]
	\arrow[""{name=0a, anchor=center, inner sep=0, pos=0.3}, phantom, from=2-1, to=1-2]
	\arrow[draw={rgb,255:red,214;green,92;blue,92}, curve={height=7.5pt}, dashed, no head, from=1a, to=0a]
\end{tikzcd}\]
and let $D=hgfe$. Observe that $D\in\B$ is cocomplete in the rightmost case, but not in the leftmost case, by analogous arguments as before. 
\end{example}

Note that the existence of a cocomplete cycle implies that $A$ is infinite-dimensional.

\begin{remark}\label{rem:cocomp}
    In this paper, we consider finite-dimensional algebras; see \Cref{rem: not_locally_gentle}. Thus, cocomplete cycles cannot exist. This fact is often made use of in our proofs in \Cref{sec:lower} and \Cref{sec:higher}, as whenever our arguments lead to the existence of a cocomplete cycle, we have reached a contradiction. 
\end{remark}

\subsection{The lower cohomology groups}\label{sec:lower}
We are now ready to start computing the Hochschild cohomology groups of an almost gentle algebra. In this section, we consider the zeroth and first cohomology groups, for which bases are described in \Cref{thm:HH0} and \Cref{thm:HH1}, respectively. Throughout the rest of the paper, we use the following standing assumptions.

\begin{setup}\label{setup}
    Let $Q$ be a quiver which is not just a single vertex with no arrows. Consider an admissible ideal $I\subseteq \Bbbk Q$ and assume that $A = \Bbbk Q/I$ is an almost gentle algebra. 
\end{setup}

The goal of this section is to find a basis of $\HH^0(A)$ and $\HH^1(A)$ using the restrictions from \ref{G1} and \ref{G2}, generalizing the results from \cite[Section~3]{ArticlicleHHgentle}. To achieve this, we work with the complex $\Bbbk(\Gamma\parallel\B)$ as introduced in \Cref{def:para_comp}. Recall that $\Gamma$ denotes the set of paths in $Q$ satisfying that every subpath of length $2$ is in $I$. Moreover, $\B$ is the basis of $A$ consisting of all paths in $Q$ with no subpath in $I$. The structure of our proofs follows that of \cite[Section~3]{ArticlicleHHgentle}, and we point out when our results deviate from those for gentle algebras. As discussed in \Cref{rem:cocomp}, we require $A$ to be finite-dimensional, meaning that there are no cocomplete cycles in $\B$. This differs from \cite{ArticlicleHHgentle}, where the algebras considered may be infinite-dimensional; see \Cref{rem: not_locally_gentle}.

For any $m\in\N_0$, a cocycle in $\Bbbk(\Gamma_m\parallel\B)$ is a pairwise disjoint sum of irreducible ones. Therefore, in all the subsequent basis computations, our strategy is to describe a set of pairwise disjoint irreducible cocycles of $\Bbbk(\Gamma_m\parallel\B)$ that span the set of all cocycles. We then construct a basis by, if necessary, removing cocycles from this set in such a way that we are left with only one element in each cohomology class and proving that the cohomology classes are linearly independent. We begin with the zeroth cohomology group, i.e.\ the kernel of $d^0$ in the complex $\Bbbk (\Gamma\parallel \B)$. The following result generalizes the finite-dimensional part of \cite[Proposition~3.3]{ArticlicleHHgentle}. 

\begin{theorem}\label{thm:HH0} Assume \Cref{setup}.
The $\Bbbk$-vector space $\operatorname{HH}^0(A)$ has a basis consisting of the cohomology classes of the following elements in $\Bbbk(\Gamma_0\parallel\B)$: 
\begin{enumerate}[label=\textit{\textbf{\arabic*}}, leftmargin=*, itemsep=6pt, ref=\textit{\textbf{\arabic*}}]
    \item\label{HH0_1} the element $1=\sum_{i\in Q_0}(e_i,e_i)$;
    \item\label{HH0_2} the pairs $(e_{s(\alpha)}, \alpha )$ where $\alpha$ is a $\mathcal{B}$-maximal path.
\end{enumerate}
\end{theorem}

\begin{proof}
We start by checking that the elements listed in the statement are in the kernel \mbox{of $d^0$}. Note first that
$$
    d^0({\sum_{i\in Q_0}(e_i,e_i)}) = \sum_{i\in Q_0}\Big( \sum_{{\substack{b\in Q_1,\\ s(b) = i}} } (b,b)- \sum_{{\substack{a\in Q_1,\\ t(a) = i}} } (a,a)  \Big) =\sum_{b\in Q_1} (b,b)- \sum_{a\in Q_1}(a,a) = 0. 
$$  
Moreover, given a $\B$-maximal path $\alpha$, it is clear that no arrow $b$ composes with $\alpha$ to form a path in $\B$. Thus, the pair $(e_{s(\alpha)},\alpha)$ must also be a cocycle.  

As $Q$ is assumed to be connected and not just consist of a single vertex, any $\B$-maximal path $\alpha$ has positive length. In particular, the elements listed in \ref{HH0_1} and \ref{HH0_2} are pairwise disjoint, and hence linearly independent. Since any cocycle is a pairwise disjoint sum of irreducible ones, it thus suffices to show that any irreducible cocycle is in the $\Bbbk$-span of the elements in the statement.

Consider a cocycle $u$ in the kernel of $d^0$ and assume that $u$ is irreducible. By \Cref{rem:w_homo}, it follows that $u$ is weight-homogeneous of some weight $l$. Since $u$ is in $\Bbbk(\Gamma_0\parallel\B)$, we have that $l\geq0$. Let us first consider the case where $l=0$. Then $u$ is a linear combination of elements $(e_i,e_i)$ for some $i\in Q_0$, i.e.\ $u= \sum_{i\in Q_0} k_i (e_i,e_i)$ with $k_i\in \Bbbk$. Since $u$ is in the kernel of $d^0$, we get
\begin{align*}
    0&=d^0(u) = \sum_{i\in Q_0}\sum _{\substack{b\in Q_1,\\ s(b) = i}} k_i(b,b) -\sum_{i\in Q_0}\sum _{\substack{a\in Q_1,\\ t(a) = i}} k_i(a,a) =\sum_{b\in Q_1}(k_{s(b)}- k_{t(b)})(b,b).
\end{align*}
As $Q$ is connected, this yields all $k_i=k$ for some $k\in \Bbbk$, meaning that $u= k\cdot 1$ is a scalar multiple of the element $1=\sum_{i\in Q_0}(e_i,e_i)$ from \ref{HH0_1}.

We now consider the case $l \geq1$. This means that for some $r>0$, we can write
$$u=\sum_{i=1}^{r} k_i (e_{s(\alpha_i)}, \alpha_i),$$
where each $k_i \in \Bbbk$ is non-zero and $\alpha_1,\dots,\alpha_r$ are pairwise distinct cycles of length $l$. Assume that for some $i\in \{1,\dots,r\}$, the cycle $\alpha_i$ is not $\mathcal{B}$-maximal. Then there must exist an arrow $b\in Q_1$ such that at least one of $b\alpha_i$ or $\alpha_ib$ is in $\B$. Assume without loss of generality that $b\alpha_i \in \B$. Since $u$ is a cocycle, there must exist an arrow $a$ and an index $j$ such that $(b, b\alpha_i) = (a, \alpha_ja)$ and $k_i-k_j = 0$. But then $a= b$ and $b\alpha_i$ must both start and end \mbox{with $b$}, implying that $\alpha_i$ is a cocomplete cycle. This contradicts our assumption that $A$ is finite-dimensional; see \Cref{rem:cocomp}. Thus, every $\alpha_i$ must be $\mathcal{B}$-maximal. As each $(e_{s(\alpha_i)},\alpha_i)$ is then a cocycle, and $u$ is assumed to be irreducible, we must have $r=1$. Hence, $u=k_1(e_{s(\alpha_1)}, \alpha_1)$ is a scalar multiple of one of the elements listed in \ref{HH0_2}.
\end{proof}

It is well known that $\HH^0(A)$ is isomorphic to the center of $A$. To see that our result above recovers this fact, consider the elements in $A$ which correspond to the listed elements in \Cref{thm:HH0}, i.e.\ $1 \in A$ and all $\B$-maximal cycles. These are central, and one can check that these elements indeed form a basis of the center of the algebra. Comparing to \cite[Proposition~3.3]{ArticlicleHHgentle}, our result agrees with that for gentle algebras when disregarding cocomplete cycles due to finite-dimensionality; see \Cref{rem:cocomp}. 

We next turn to $\HH^1(A)$, which requires considerably more work. The goal is to prove \Cref{thm:HH1}, which generalizes the finite-dimensional part of \cite[Proposition~3.5]{ArticlicleHHgentle}. To achieve this, we first identify three cases into which a rank $1$ cocycle that is not a coboundary must fall. We do this in the proposition below, which is an analogue of \cite[Lemma~3.4]{ArticlicleHHgentle}. It is important to note that any pair satisfying one of the conditions in \Cref{lem:1cocycles} is a cocycle, but it might also be a coboundary. Eliminating these coboundaries is the purpose of \Cref{lem:loop_val,lem:branch,lem:skeleton,lem:heart}. In the proofs of these results, we provide more detail than in \cite{ArticlicleHHgentle}, extending results from \cite{LieHH1} to the almost gentle setup.

In case \ref{cond:1cocyclei} of the following proposition, the restrictions we put on the arrow $c$ are equivalent to requiring that $c$ is a length $1$ \emph{relation-isolated} complete cycle. This notion is defined in \Cref{def:rel_is} and is useful for the description of the higher Hochschild cohomology groups; see \Cref{sec:higher}. To see that \cref{lem:1cocycles} indeed recovers the finite-dimensional part of \cite[Lemma~3.4]{ArticlicleHHgentle}, we refer to the discussion after the proof of \cref{thm:HH1}.

\begin{proposition}\label{lem:1cocycles}
    Assume \Cref{setup}. Any cocycle $u\in \Gamma_1 \parallel\mathcal{B}$ that is not a coboundary satisfies one of the following conditions:
\begin{enumerate}[label=(\roman*), ref=(\roman*)] 
      \item\label{cond:1cocyclei} We have $\mathrm{char}(\Bbbk) = 2$ and $u= (c,e_{s(c)})$, where $c$ is a looping arrow such that \mbox{$c^2\in I$} and there exists no arrow $b\neq c$ such that $bc\in I$ or $cb\in I$.
      \item\label{cond:1cocycleii} We have $u=(c,\alpha)$, where $c\in Q_1$ and $\alpha$ is a $\mathcal{B}$-maximal path such that $\alpha$ neither starts nor ends with $c$.
      \item\label{cond:1cocycleiii} We have $u=(c,c)$ for some $c\in Q_1$.
\end{enumerate}
Conversely, any element $u\in \Gamma_1 \parallel\mathcal{B}$ satisfying one of the above conditions is a cocycle.
\end{proposition}

\begin{proof}
    We start by showing that any element $u\in \Gamma_1 \parallel\mathcal{B}$ satisfying one of the three conditions in the statement is in the kernel of $d^1$. Assume first that $c$ is a looping arrow of the form described \mbox{in \ref{cond:1cocyclei}}. This assumption ensures that we get
    $$d^1(c,e_{s(c)})=(c^2,c)+ (c^2,c),$$
    which is zero if the characteristic of the field is $2$, confirming that $(c,e_{s(c)})$ is then a cocycle. In the second case, the path $\alpha$ is assumed to be $\B$-maximal, so no arrow can be composed with it to yield a path in $\B$. Finally, observe that for any arrow $c$, there is no arrow $b$ such that $bc\in \Gamma$ and $bc\in \B$. The same is true when composing on the right. Thus, all the listed pairs in \ref{cond:1cocycleiii} are cocycles.
    
    We move on to show the main statement. Assume that $u=(c,\alpha)\in \Gamma_1\parallel \mathcal{B}$ is a cocycle but not a coboundary. Recall that $c$ is an arrow and that $c\parallel \alpha$.

    Suppose first that there exists an arrow $b\in Q_1$ such that $(bc,b\alpha)\in \Gamma_2\parallel\mathcal{B}$. Since $d^1(u)=0$, there must exist an arrow $a$ such that $(ca,\alpha a)\in \Gamma_2\parallel\mathcal{B}$ and
    $$
    (bc,b\alpha) +(ca, \alpha a) = 0
    $$
    in $\Bbbk (\Gamma_2\parallel\B)$. The only way for this to be true is if $(bc,b\alpha) =(ca, \alpha a)$ and the characteristic of the field $\Bbbk$ is $2$. For the equality to hold, we need that $bc= ca$, i.e.\ that $b=a= c$, and that $c$ is a loop with $c^2\in I$. In this case,  we must have $\alpha = e_{s(c)}$. Since we get $b=c$, there can be no arrow $b'\neq c$ such that $(b'c, b') \in \Gamma_2\parallel\B$. Moreover, by the dual of the argument above, there can be no arrow $b'\neq c$ such that $(cb', b') \in \Gamma_2\parallel\B$. Hence, the condition described in \ref{cond:1cocyclei} holds.

    Now assume there exists no arrow $b$ such that $(bc, b\alpha)\in \Gamma_2\parallel\mathcal{B}$ or $(cb, \alpha b)\in \Gamma_2\parallel\mathcal{B}$. If $\lvert\alpha\rvert=0$, then $\alpha$ is an idempotent. In particular, this yields that $c$ is a loop and that $b\alpha, \alpha b \in \B$ for any composable \mbox{arrow $b$}. For our assumption to hold, we must hence have that $c$ is $\Gamma$-maximal. However, if a loop is $\Gamma$-maximal, it is cocomplete and $A$ is not finite-dimensional; see \cref{rem:cocomp}. Thus, the length of $\alpha$ cannot be $0$. 

    Suppose next that $\lvert\alpha\rvert=1$, i.e.\ that $\alpha$ is an arrow. If $\alpha= c$, then $u$ satisfies \ref{cond:1cocycleiii}. We show that if $\alpha \neq c$, then $u$ is of the form described in \ref{cond:1cocycleii}. For this, assume that $\alpha$ is not $\B$-maximal. Without loss of generality, we may assume that there is an arrow $b$ in $Q$ such that $b\alpha\in \B$. Since $\alpha\neq c$, \ref{G2} implies that $bc\in I$. Then $(bc,b\alpha)\in\Gamma_2\parallel \B$, contradicting our assumption. Thus, $\alpha$ must be $\mathcal{B}$-maximal, which yields that $u$ satisfies \ref{cond:1cocycleii}.
    
    We are left with the case $\lvert\alpha\rvert\geq 2$. If $\alpha$ neither starts nor ends with $c$, then we can apply analogous arguments as before to see that $\alpha$ must be $\B$-maximal, yielding that $u$ is of the form described in \ref{cond:1cocycleii}. If $\alpha$ ends with $c$, then $\alpha = cC$ for some cycle $C\in \B$. Then there must exist an arrow $b$ such that $Cb\in \B$. Otherwise, we would have $d^0(e_{s(C)}, C) = (c, cC) = u$, which cannot hold because $u$ is not a coboundary. We know that $cb\notin I$, as there exists no arrow $b$ such that $(cb, \alpha b)\in \Gamma_2\parallel\mathcal{B}$ by assumption. Since both $cb\in\B$ and $cC\in \B$, it follows from \ref{G2} that $b$ must be the last arrow of $C$. The fact that $Cb\in\B$ thus implies that $C$ is a cocomplete cycle, which is a contradiction as $A$ is finite-dimensional; see \Cref{rem:cocomp}. The argument in the case where $\alpha$ starts with $c$ is similar. Hence, $\alpha$ cannot be a path longer than $1$ starting or ending with $c$, and the statement holds.  
\end{proof}

As pointed out before, an element satisfying one of the three conditions in \Cref{lem:1cocycles} may be a coboundary. A natural next step is to determine precisely when this occurs. It is clear from the definition of the differential that a pair $(c,\alpha) \in \Gamma_1 \parallel\mathcal{B}$ can only be a coboundary if $\alpha$ either starts or ends with $c$. Therefore, the elements described in \mbox{\ref{cond:1cocyclei} and \ref{cond:1cocycleii}} are not in the image of $d^0$. The same is not true, however, for elements of the form $(c,c)$ for certain arrows $c$. We therefore investigate these cocycles further, validating that the result \cite[Lemma~3.10]{LieHH1}, which is originally proved for gentle algebras, holds in our more general setup.

\begin{lemma}\label{lem:loop_val}
    Assume \Cref{setup} and let $c\in Q_1$ be an arrow. If the valency of either the source or target of $c$ is $1$, then $(c,c)$ is a coboundary. Moreover, if $c$ is a loop, then $(c,c)$ is not a coboundary.
\end{lemma}

\begin{proof}
    Starting with the first statement, let $c$ be an arrow such that either $$\operatorname{val}(s(c))=1 ~~\text{ or }~ \operatorname{val}(t(c))=1.$$ Denote the vertex with valency $1$ by $i$. Recall that $d^0(e_i,e_i)$ is given as the sum of all elements $(b,b)$ such that $b$ is an arrow starting in $i$ minus the sum of all elements $(a, a)$ such that $a$ is an arrow ending in $i$. It follows immediately that $$d^0(e_i,e_i) =\pm (c,c),$$ and hence $(c,c)$ is a coboundary.

    For the second statement, suppose $c$ is a looping arrow. The only way for $(c,c)$ to show up as a summand in the expression $d^0(\gamma,\alpha)$ for $(\gamma,\alpha) \in \Gamma_0\parallel\mathcal{B}$ is if $(\gamma,\alpha)=(e_{s(c)},e_{s(c)})$. However, since $c$ is a loop, the element $(c,c)$ appears twice in $d^0(e_{s(c)},e_{s(c)})$ with opposite signs. Hence, $(c,c)$ is not a coboundary.
\end{proof}

We continue by identifying more arrows $c$ for which $(c,c)$ is a coboundary. For this, let $H$ be the heart, $S$ the skeleton and $F$ the union of all branches in $Q$, as defined in \Cref{def:HSF}. Recall that $Q_1 = H_1\sqcup S_1 \sqcup F_1$. We consider these three sets of arrows separately, starting with the arrows appearing in a branch, for which we follow the proof of \cite[Lemma~3.11]{LieHH1}. Given a set of arrows $X\subseteq Q_1$, we let $\operatorname{val}_{Q\setminus X}(i)$ denote the valency of the \mbox{vertex $i$} in the subquiver of $Q$ obtained by removing the arrows in $X$.

\begin{lemma} \label{lem:branch}
    Assume \Cref{setup} and let $f\in F$ be a branch of $Q$. Then the element $(c,c)$ is a coboundary for any arrow $c $ \mbox{in $f$}.
\end{lemma}

\begin{proof}
    Let $f_1$ be the set of all arrows in the branch $f$, and assume that $f_1\neq\varnothing$. We define a subset of $f_1$ consisting of arrows that are known to yield coboundaries by letting 
    $$P_0\coloneq \{c\in f_1\mid  \operatorname{val}(s(c))=1 \,\text{ or } \operatorname{val}(t(c))=1 \}.$$ Since $f$ has at least one vertex of valency $1$, we have $P_0\neq \varnothing$. By \Cref{lem:loop_val}, we know that $(c,c)$ is a coboundary for any $c\in P_0$. Now, let
    $$P_1\coloneq \{c\in f_1\setminus P_0\mid \operatorname{val}_{Q \setminus P_0}(s(c))=1 \,\text{ or } \operatorname{val}_{Q \setminus P_0}(t(c))=1 \}.$$
    If $P_1= \varnothing$, we are done. Otherwise, consider $c\in P_1$ and let $j$ be a vertex that is incident \mbox{with $c$} and satisfies $\operatorname{val}_{Q \setminus P_0}(j)=1$. Note that $\operatorname{val}(j) \geq 2$ and that there are $\operatorname{val}(j)-1$ arrows in $P_0$ incident to $j$. Index these arrows by $\{b_i\}$ for $i\in\{1,\dots,\operatorname{val}(j)-1\}$. We now observe that
    $$
        d^0(e_j,e_j) = \pm (c,c) + \sum_{i=1}^{\operatorname{val}(j)-1} \pm(b_i, b_i),
    $$
    where the signs depend on whether $j$ is the source or the target of the arrow. Since $b_i \in P_0$ for each $i$, we know that every pair $(b_i,b_i)$ is a coboundary. Rewriting the equality, we get
    $$
        (c,c)= \pm d^0(e_j,e_j) + \sum_{i=1}^{\operatorname{val}(j)-1} \pm(b_i, b_i).
    $$
    Hence, $(c, c)$ is a sum of coboundaries, so $(c, c)\in \im(d^0)$. Since $Q$ is finite, this argument can be repeated until $P_l=\varnothing$ for some integer $l$. Thus, the element $(c,c)$ is a coboundary for any arrow $c$ in $f$.
\end{proof} 

We next consider arrows in the skeleton of $Q$. The following result corresponds to \cite[Lemma~3.12]{LieHH1}.

\begin{lemma}\label{lem:skeleton}
    Assume \Cref{setup}. Given an arrow $c$ in the skeleton of $Q$, the element $(c, c)$ is a coboundary.  
\end{lemma}

\begin{proof}
    It follows from \Cref{lem:branch} that $Q$ can be assumed to have no branches. Denote the skeleton of $Q$ by $S$ and assume that it is not trivial. It follows from \Cref{def:HSF} that there exists a connected component $D$ of $H$ such that only one arrow in $S$ is incident to $D_0$. Call this arrow $c$. Note that since $Q$ is assumed to have no branches, this is the only arrow in $Q_1\setminus D_1$ which is incident to $D_0$. Consequently, one can observe that
    $$
        \sum_{i\in D_0}d^0(e_i,e_i) = \sum_{i\in D_0}\big(\sum_{{\substack{b\in Q_1,\\ s(b) = i}} }(b,b) - \sum_{{\substack{a\in Q_1,\\ t(a) = i}} }(a,a)\big) = \pm(c,c),
    $$
    as each arrow in $D$ is incident with two vertices in $D_0$, and therefore appears twice with opposite signs. Hence, the element $(c,c)$ is a coboundary. 
    
    Let $i$ be the vertex that $c$ is incident with that is not in $D_0$. Assume that $\operatorname{val}_{Q\setminus\{c\}}(i)=1$ and denote the arrow in $Q\setminus\{c\}$ that is incident with $i$ by $c'$. By analogous arguments as in the proof of \Cref{lem:branch}, the element $(c',c')$ must also be in the image of $d^0$. This process can be iterated until one reaches an arrow adjacent to a vertex $j$ with $\operatorname{val}(j)\geq3$. If there are only two connected components of $H$, then we are done. If not, consider the subquiver \mbox{of $Q$} obtained by removing $D$ and the arrows of the skeleton that have already been shown to yield coboundaries. Denote the skeleton of this subquiver by $S'$. There must now exist at least one connected component $D'$ of $H$ such that exactly one arrow of $S'$ is incident to $D'_0$, and we can repeat the procedure from here. Due to the finiteness of $Q$, this process must terminate, allowing us to conclude that all arrows in the skeleton yield coboundaries.
\end{proof} 

The two lemmas above tell us that any arrow $c$ in either the skeleton or a branch of~$Q$ represents a coboundary $(c,c)$. We now consider the heart of $Q$, and investigate which arrows contribute a dimension to $\HH^1(A)$. Again, we follow the argument from the paper~\cite{LieHH1}, where a similar result for gentle algebras is shown in \cite[Lemma~3.13]{LieHH1}. 

\begin{proposition}\label{lem:heart}
    Assume \Cref{setup} and let $T$ be a spanning tree of $Q$. Consider the subspace $Z\subseteq\HH^1(A)$ spanned by the cohomology classes of the cocycles of the form $(a,a)$ for any $a\in Q_1$. Then $Z$ has a basis consisting of the cohomology classes of $(c,c)$ for all arrows $c$ not in $T$.
\end{proposition}

\begin{proof} 
    Let $Z\subseteq \HH^1(A)$ be defined as in the statement. Note that the arrows in the branches and the skeleton of $Q$ must be part of any spanning tree. The cocycles of the form $(a,a)$ corresponding to these arrows were shown to be coboundaries in \Cref{lem:branch,lem:skeleton}. Moreover, if $c$ is a loop, then the cocycle $(c,c)$ is not a coboundary by \cref{lem:loop_val}. Note that a loop can never be part of a spanning tree. It follows that we can assume that $Q$ has no loops or branches, and that the heart of $Q$ is $Q$ itself. We let $T$ be a spanning tree of~$Q$ and use the notation $U =Q_1\setminus T_1$. Recall that $\vert U \vert = \vert Q_1\vert-\vert Q_0\vert+1$ since $\vert T_1 \vert = \vert Q_0\vert-1$. 

    Let $V \subseteq \operatorname{Ker}d^1$ denote the subspace spanned by the elements $(a,a)$ for $a \in Q_1$, and note that $Z$ is the image of $V$ under the quotient map to $\HH^1(A)$. We moreover consider the subspace $W \subseteq \operatorname{Im}d^0$ spanned by the set $\{d^0(e_i,e_i) \mid i\in Q_0\}$. It follows from the definition of the differential that $V \cap \operatorname{Im}d^0=W$. Consequently, we know that $Z \simeq V\hspace{0.01em}/\hspace{0.1em}W$.
   
    As coboundaries are zero in cohomology, we study the set of equations $d^{{0}}(e_i,e_i) = 0$ for $i\in Q_0$. Consider the matrix $\bf{M}$ arising from this set of equations. The matrix has $\vert Q_0\vert $ rows and $\vert Q_1\vert$ columns. We choose to place the columns corresponding to arrows in $U$ last. Observe that any pair $(c,c)$ appearing in $d^0(e_i,e_i)$ has coefficient $+1$ if $s(c)=i$ and $-1$ if $t(c)=i$. Therefore, the matrix $\textbf{M}$ is the incidence matrix of $Q$. It is well known that the rank of this matrix is $\vert Q_0\vert-1$, and hence the dimension of $Z \simeq V\hspace{0.01em}/\hspace{0.1em}W$ is $\vert Q_1\vert-\vert Q_0\vert+1$. The reduced form of $\bf{M}$ has the following shape
    {
    \addtolength{\abovedisplayskip}{0.3em}
    \addtolength{\abovedisplayshortskip}{0.3em}
    \addtolength{\belowdisplayskip}{0.3em}
    \addtolength{\belowdisplayshortskip}{0.3em}
    \[
\begin{pmatrix}
1 & 0 & 0 & \cdots & 0 & * & \cdots & * \\
0 & 1 & 0 & \cdots & 0 & * & \cdots & * \\
0 & 0 & 1 & \cdots & 0 & * & \cdots & * \\
\vdots & \vdots & \vdots & \ddots & \vdots & \vdots &  & \vdots \\
0 & 0 & 0 & \cdots & 1 & * & \cdots & * \\
0 & 0 & 0 & \cdots & 0 & 0 & \cdots & 0
\end{pmatrix}\!,
\]
}%
    where the rightmost $\vert Q_1\vert-\vert Q_0\vert+1$ columns are indexed by arrows in $U$ and the identity block arises from the incidence matrix of the tree $T$. It follows that each cohomology class of an element $(a,a)$ with $a$ in $Q_1$ can be written as a linear combination of the cohomology classes of the pairs $(c,c)$ with $c \in U$. Hence, these cohomology classes span the subspace $Z \subseteq \HH^1(A)$. Since $\dim Z = \vert Q_1\vert-\vert Q_0\vert+1$, this set of cohomology classes is also linearly independent. This allows us to conclude that the cohomology classes of the pairs $(c,c)$ with $c \in U$ form a basis of $Z$. 
\end{proof}

Combining the above results, we now have a complete understanding of the rank $1$ cocycles in $\Bbbk(\Gamma_1\parallel \B)$ that are not coboundaries. In order to prove \Cref{thm:HH1}, we furthermore need to show that all irreducible $1$-cocycles that are not coboundaries are of rank $1$. The basis presented below generalizes the one presented in \cite[Proposition~3.5]{ArticlicleHHgentle} in the finite-dimensional case.

\begin{theorem} \label{thm:HH1}
    Assume \Cref{setup} and let $T $ be a spanning tree of $Q$. The $\Bbbk$-vector space $\HH^1(A)$ has a basis consisting of the cohomology classes of the following elements in \mbox{$\Bbbk(\Gamma_1\parallel\B)$:} 

\begin{enumerate}[label=\textit{\textbf{\arabic*}}, leftmargin=*, itemsep=6pt, ref=\textit{\textbf{\arabic*}}] 
        \item\label{cond:HH1i} 
        the pairs $(c,e_{s(c)})$ if $\mathrm{char}(\Bbbk) = 2$ and where $c$ is a looping arrow such that $c^2\in I$ and there exists no arrow $b\neq c$ such that $bc\in I$ or $cb\in I$; 
      \item\label{cond:HH1ii} the pairs $(c,\alpha)$ where $c\in Q_1$ and $\alpha$ is a $\mathcal{B}$-maximal path such that $\alpha$ neither starts nor ends with $c$;
      \item\label{cond:HH1iii} the pairs $(c,c)$ for $c\in Q_1 \setminus T$.
      \end{enumerate}
\end{theorem}

\begin{proof}
     Observe first that all the listed elements are pairwise disjoint and that no element of the form described in \ref{cond:HH1i} or \ref{cond:HH1ii} in the statement can appear as a summand in a coboundary. Since the cohomology classes of the elements in \ref{cond:HH1iii} are linearly independent by \Cref{lem:heart}, this implies that the pairs listed in the statement represent linearly independent cohomology classes. 

     We next aim to show that the cohomology classes of the listed elements span $\HH^1(A)$. As coboundaries are zero in $\HH^1(A)$, it suffices to consider cocycles that are not coboundaries. It thus follows from \Cref{lem:1cocycles,lem:heart} that the cohomology classes of the rank $1$ irreducible cocycles must all be in the $\Bbbk$-span of the cohomology classes of the pairs listed in the statement. Since every cocycle is a pairwise disjoint sum of irreducible ones, it only remains to show that there are no irreducible cocycles in $\Bbbk(\Gamma_1\parallel\mathcal{B})$ of rank higher than $1$ that are not coboundaries.
         
     Let $u\in \operatorname{Ker}(d^1)$ be an irreducible cocycle of rank $r\geq 2$ that is not a coboundary. Since $u$ is irreducible, we know it is weight-homogeneous of some weight $l$ by \Cref{rem:w_homo}. As all elements of $\Gamma_1$ are of length 1, we have $l\geq -1$. We write $u$ as
     $$u= k_1(c_1,\alpha_1) + \dots + k_r(c_r,\alpha_r),$$
     where $(c_i,\alpha_i)\in \Gamma_1\parallel \mathcal{B}$ are pairwise different and $k_i$ are non-zero $\Bbbk$-coefficients for all $i\in \{1,\dots,r\}$. Since $u$ is irreducible, $d^1(c_i,\alpha_i)\neq 0$ for any $i$. Recall that $d^1(u)$ is
    \begin{equation}\label{eq:d^1(u)}
        d^1(u) = \sum_{i=1}^rk_i\Bigl(\sum_{\substack{b\in Q_1, \\ (bc_i, b\alpha_i)\in\Gamma_2\parallel\mathcal{B}}} (bc_i, b\alpha_i) +\sum_{\substack{a\in Q_1,\\ (c_ia, \alpha_ia)\in \Gamma_2\parallel\mathcal{B}}} (c_ia, \alpha_ia)\Bigr) =0.
     \end{equation}

    Now we study what happens to the first summand of $u$, namely $k_1(c_1,\alpha_1)$. As previously remarked, $(c_1,\alpha_1)$ cannot be a cocycle because $u$ is assumed to be irreducible. Thus, we may without loss of generality assume that there exists one arrow $b$ such that $bc_1\in \Gamma_2$ and $b\alpha_1\in \mathcal{B}$. Since $d^1(u)=0$, there must then exist an arrow $a\in Q_1$ and an index $i\in \{1,\dots,r\}$ such that $(c_ia,\alpha_ia)=(bc_1, b\alpha_1)$ and $k_i+k_1 = 0$. 
    
    Consider $i=1$. Then we must have $2k_1=0$, i.e.\ that the characteristic of the field is $2$. The equality $(c_1a,\alpha_1a)=(bc_1, b\alpha_1)$ implies that $c_1 = a = b $, that $c_1^2\in I$ and that $\alpha_1 = e_{s(c_1)}$. However, we know from (\ref{eq:d^1(u)}) that there is no arrow $b'\neq c_1$ such that $(b'c_1, b')\in \Gamma_2\parallel \B$ or $(c_1b', b')\in \Gamma_2\parallel \B$, meaning that $(c_1, \alpha_1)$ is a cocycle by \Cref{lem:1cocycles}. Hence, we can conclude that $i>1$.

    Assume now that the weight of $(c_1, \alpha_1)$ is $l=-1$, i.e.\ that $\lvert\alpha_j\rvert=0$ for all $j$. Then the equality $(c_ia, \alpha_ia)=(bc_1, b\alpha_1)$ implies $a=b$, as $\alpha_i$ and $\alpha_1$ are both idempotents. It follows that $c_i=c_1$ and $\alpha_i = \alpha_1 = e_{s(c_1)}$. This is a contradiction, since all pairs appearing in $u$ are assumed to be pairwise different. 

    Consider $l= 0$, i.e.\ $\lvert\alpha_j\rvert= 1$ for all $j$. Observe that then the only way to obtain $(c_ia, \alpha_ia)=(bc_1, b\alpha_1)$ is if $(c_1, \alpha_1)= (a,a)$, which is impossible since $(a,a)$ is a cocycle by \Cref{lem:1cocycles}. 

    The case $l\geq 1$ also yields a contradiction. To see this, consider the equality, $$(c_ia, \alpha_ia)=(bc_1, b\alpha_1)$$ for $\vert\alpha_i\vert = \vert \alpha_1\vert \geq 2$. We get that $c_i = b$ and $c_1 = a$. Furthermore, there must exist some cycle $C\in \B$ such that $\alpha_i = bC$ and $\alpha_1 = Ca$. However, by \Cref{rem:only_one_arrow}, this yields 
    $$
        d^{0}(k_i(e_{s(C)}, C)) = k_i(b, bC)-k_i(a,Ca) = k_i(c_i, \alpha_i) + k_1(c_1, \alpha_1). 
    $$
    Thus, the sum $k_i(c_i, \alpha_i) + k_1(c_1, \alpha_1)$ is a coboundary, and therefore a cocycle. Since $u$ is irreducible, we must have $u= k_i(c_i, \alpha_i) + k_1(c_1, \alpha_1)$, contradicting the assumption that $u$ is not a coboundary. Hence, every irreducible $1$-cocycle that is not a coboundary is of rank $1$, and the statement follows. 
 \end{proof}

At this point, two observations should be highlighted to make it clear that our results for almost gentle algebras recover the finite-dimensional parts of the analogous results for gentle algebras \mbox{from \cite{ArticlicleHHgentle}}. In \cite[Proposition~3.5]{ArticlicleHHgentle}, the two cases that correspond to \ref{cond:HH1i}~and~\ref{cond:HH1ii} in \cref{thm:HH1} look slightly different. In case \ref{cond:HH1i}, we impose the extra requirement that there is no arrow except the loop itself that concatenates to a relation with the loop. Note that in the gentle case, this is always true, as ensured by \ref{G3}. Moreover, in \cite[Proposition~3.5]{ArticlicleHHgentle}, one of the listed sets of elements yielding a basis of $\HH^1(A)$ is the pairs of the form $(c, \alpha) \in \Gamma_1\parallel\B$ such that $c$ is a $\Gamma$-maximal arrow and $\alpha$ neither starts nor ends \mbox{with $c$}. In \ref{cond:HH1ii}, however, we have instead put the maximality restriction on $\alpha$. As we see in the following proposition, this is equivalent in the gentle case as long as both paths are of positive length. However, in the almost gentle case, due to the removal \mbox{of \ref{G3}}, it is less restrictive to impose the condition on $\alpha$.

\begin{proposition}\label{prop:maximality}
     Let $A$ be a gentle algebra satisfying \Cref{setup} and consider \mbox{$(\gamma, \alpha)\in \Gamma \parallel \B$}. Assume that both $\gamma$ and $\alpha$ have positive length and that $\gamma$ and $\alpha$ neither start nor end with the same arrow. Then $\gamma$ is ${\Gamma}$-maximal if and only if $\alpha$ is ${\B}$-maximal. 
\end{proposition}

 \begin{proof}
    We prove only one implication, as the argument for the other direction is analogous. Let $\alpha$ be ${\B}$-maximal. Assume that there exists an arrow $a$ such that $\gamma a\in \Gamma$. Then $\gamma_1a\in I$ for the first arrow $\gamma_1$ of $\gamma$. Thus, by \ref{G3}, we get $\alpha_1a\notin I $ for the first arrow $\alpha_1$ of $\alpha$. However, this implies that $\alpha a\in \B$, which is a contradiction since $\alpha$ is $\B$-maximal. Therefore, there can exist no arrow $a$ such that $\gamma a\in \Gamma$. By dual arguments, there exists no arrow $b$ such that $b\gamma \in \Gamma$, and we can conclude that $\gamma$ is ${\Gamma}$-maximal.
 \end{proof}

\subsection{The higher cohomology groups}\label{sec:higher}
 
In this section, we move on to study the higher-degree Hochschild cohomology groups. We continue to work under the standing assumptions described in \Cref{setup}. In particular, the algebra $A$ is almost gentle. The overall aim is to describe a basis of $\HH^m(A)$ for $m \geq 2$, which is done in \Cref{thm:HHm}. The strategy in our proofs is to describe the irreducible $m$-cocycles that are not coboundaries of rank $1$ and of higher rank, and combine these to a basis of the $m$-th Hochschild cohomology group. To do this, however, we need to develop some preliminary results. We start by presenting a new definition. 

Recall from \Cref{sec:setup} that a complete cycle $C$ is a cycle in $\Gamma$ such that $C^2\in \Gamma$. Now we introduce the notion of a relation-isolated complete cycle. 

\begin{definition}\label{def:rel_is}
   Let $C\in \Gamma$ be a complete cycle. We say that $C$ is \emph{weakly relation-isolated} if $bC\in \Gamma$ (resp.\ $Cb\in \Gamma$) for $b \in Q_1$ implies that $b$ is the first (resp.\ last) arrow of $C$. Moreover, we call $C$ \emph{relation-isolated} if every rotation $\rot^i(C)$ of $C$ is weakly relation-isolated.
\end{definition}

We illustrate the definition above in some examples.

\begin{example}
Consider the following quivers, with quadratic relations as indicated by the red dashed lines:  
{\fontsize{10pt}{12pt}\selectfont

\vspace{-0.7em}
\[\begin{tikzcd}[row sep=1.8em, column sep=1.8em]
	&& 3 &&&&& 2 && 5 & \\
	1 & 2 && 4 & 6 && 3 && 1 && 6 \\
	&& 5 &&&&& 4 && 7 \\
	&& 3 &&&&& 2 && 5 \\
	1 & 2 && 4 & 6 && 3 && 1 && 6 \\
	&& 5 &&&&& 4 && 7
	\arrow[""{name=0, anchor=center, inner sep=0}, "b", from=1-3, to=2-4]
	\arrow[""{name=1, anchor=center, inner sep=0}, "b"', from=1-8, to=2-7]
	\arrow[""{name=2, anchor=center, inner sep=0}, "f", from=1-10, to=2-11]
	\arrow[""{name=3, anchor=center, inner sep=0}, "e", from=2-1, to=2-2]
	\arrow[""{name=4, anchor=center, inner sep=0}, "a", from=2-2, to=1-3]
	\arrow[""{name=5, anchor=center, inner sep=0}, "f", from=2-4, to=2-5]
	\arrow[""{name=6, anchor=center, inner sep=0}, "c", from=2-4, to=3-3]
	\arrow[""{name=7, anchor=center, inner sep=0}, "c"', from=2-7, to=3-8]
	\arrow[""{name=8, anchor=center, inner sep=0}, "a"', from=2-9, to=1-8]
	\arrow[""{name=9, anchor=center, inner sep=0}, "e", from=2-9, to=1-10]
	\arrow[""{name=10, anchor=center, inner sep=0}, "g", from=2-11, to=3-10]
	\arrow[""{name=11, anchor=center, inner sep=0}, "d", from=3-3, to=2-2]
	\arrow[""{name=12, anchor=center, inner sep=0}, "d"', from=3-8, to=2-9]
	\arrow[""{name=13, anchor=center, inner sep=0}, "h", from=3-10, to=2-9]
	\arrow[""{name=14, anchor=center, inner sep=0}, "b", from=4-3, to=5-4]
	\arrow[""{name=15, anchor=center, inner sep=0}, "b"', from=4-8, to=5-7]
	\arrow[""{name=16, anchor=center, inner sep=0}, "f", from=4-10, to=5-11]
	\arrow["e", from=5-1, to=5-2]
	\arrow[""{name=17, anchor=center, inner sep=0}, "a", from=5-2, to=4-3]
	\arrow["f", from=5-4, to=5-5]
	\arrow[""{name=18, anchor=center, inner sep=0}, "c", from=5-4, to=6-3]
	\arrow[""{name=19, anchor=center, inner sep=0}, "c"', from=5-7, to=6-8]
	\arrow[""{name=20, anchor=center, inner sep=0}, "a"', from=5-9, to=4-8]
	\arrow[""{name=21, anchor=center, inner sep=0}, "e", from=5-9, to=4-10]
	\arrow[""{name=22, anchor=center, inner sep=0}, "g", from=5-11, to=6-10]
	\arrow[""{name=23, anchor=center, inner sep=0}, "d", from=6-3, to=5-2]
	\arrow[""{name=24, anchor=center, inner sep=0}, "d"', from=6-8, to=5-9]
	\arrow[""{name=25, anchor=center, inner sep=0}, "h", from=6-10, to=5-9]
	\arrow[""{name=3a, anchor=center, inner sep=0, pos=0.7}, phantom, from=2-1, to=2-2]
	\arrow[""{name=4a, anchor=center, inner sep=0, pos=0.3}, phantom, from=2-2, to=1-3]
	\arrow[""{name=4b, anchor=center, inner sep=0, pos=0.7}, phantom, from=2-2, to=1-3]
	\arrow[""{name=0a, anchor=center, inner sep=0, pos=0.3}, phantom, from=1-3, to=2-4]
	\arrow[""{name=0b, anchor=center, inner sep=0, pos=0.7}, phantom, from=1-3, to=2-4]
	\arrow[""{name=5a, anchor=center, inner sep=0, pos=0.3}, phantom, from=2-4, to=2-5]
	\arrow[""{name=6a, anchor=center, inner sep=0, pos=0.3}, phantom, from=2-4, to=3-3]
	\arrow[""{name=6b, anchor=center, inner sep=0, pos=0.7}, phantom, from=2-4, to=3-3]
	\arrow[""{name=11a, anchor=center, inner sep=0, pos=0.3}, phantom, from=3-3, to=2-2]
	\arrow[""{name=11b, anchor=center, inner sep=0, pos=0.7}, phantom, from=3-3, to=2-2]
	\arrow[""{name=1a, anchor=center, inner sep=0, pos=0.7}, phantom, from=1-8, to=2-7]
	\arrow[""{name=1b, anchor=center, inner sep=0, pos=0.3}, phantom, from=1-8, to=2-7]
	\arrow[""{name=7a, anchor=center, inner sep=0, pos=0.3}, phantom, from=2-7, to=3-8]
	\arrow[""{name=7b, anchor=center, inner sep=0, pos=0.7}, phantom, from=2-7, to=3-8]
	\arrow[""{name=8a, anchor=center, inner sep=0, pos=0.3}, phantom, from=2-9, to=1-8]
	\arrow[""{name=8b, anchor=center, inner sep=0, pos=0.7}, phantom, from=2-9, to=1-8]
	\arrow[""{name=9a, anchor=center, inner sep=0, pos=0.3}, phantom, from=2-9, to=1-10]
	\arrow[""{name=12a, anchor=center, inner sep=0, pos=0.3}, phantom, from=3-8, to=2-9]
	\arrow[""{name=12b, anchor=center, inner sep=0, pos=0.7}, phantom, from=3-8, to=2-9]
	\arrow[""{name=13a, anchor=center, inner sep=0, pos=0.3}, phantom, from=3-10, to=2-9]
	\arrow[""{name=13b, anchor=center, inner sep=0, pos=0.7}, phantom, from=3-10, to=2-9]
	\arrow[""{name=9b, anchor=center, inner sep=0, pos=0.7}, phantom, from=2-9, to=1-10]
	\arrow[""{name=2a, anchor=center, inner sep=0, pos=0.3}, phantom, from=1-10, to=2-11]
	\arrow[""{name=2b, anchor=center, inner sep=0, pos=0.7}, phantom, from=1-10, to=2-11]
	\arrow[""{name=10a, anchor=center, inner sep=0, pos=0.3}, phantom, from=2-11, to=3-10]
	\arrow[""{name=10b, anchor=center, inner sep=0, pos=0.7}, phantom, from=2-11, to=3-10]
	\arrow[""{name=17a, anchor=center, inner sep=0, pos=0.3}, phantom, from=5-2, to=4-3]
	\arrow[""{name=17b, anchor=center, inner sep=0, pos=0.7}, phantom, from=5-2, to=4-3]
	\arrow[""{name=14a, anchor=center, inner sep=0, pos=0.3}, phantom, from=4-3, to=5-4]
	\arrow[""{name=14b, anchor=center, inner sep=0, pos=0.7}, phantom, from=4-3, to=5-4]
	\arrow[""{name=18a, anchor=center, inner sep=0, pos=0.3}, phantom, from=5-4, to=6-3]
	\arrow[""{name=18b, anchor=center, inner sep=0, pos=0.7}, phantom, from=5-4, to=6-3]
	\arrow[""{name=23a, anchor=center, inner sep=0, pos=0.3}, phantom, from=6-3, to=5-2]
	\arrow[""{name=23b, anchor=center, inner sep=0, pos=0.7}, phantom, from=6-3, to=5-2]
	\arrow[""{name=15a, anchor=center, inner sep=0, pos=0.7}, phantom, from=4-8, to=5-7]
    \arrow[""{name=15b, anchor=center, inner sep=0, pos=0.3}, phantom, from=4-8, to=5-7]
	\arrow[""{name=19a, anchor=center, inner sep=0, pos=0.3}, phantom, from=5-7, to=6-8]
	\arrow[""{name=19b, anchor=center, inner sep=0, pos=0.7}, phantom, from=5-7, to=6-8]
	\arrow[""{name=20a, anchor=center, inner sep=0, pos=0.3}, phantom, from=5-9, to=4-8]
	\arrow[""{name=20b, anchor=center, inner sep=0, pos=0.7}, phantom, from=5-9, to=4-8]
	\arrow[""{name=21a, anchor=center, inner sep=0, pos=0.3}, phantom, from=5-9, to=4-10]
	\arrow[""{name=24a, anchor=center, inner sep=0, pos=0.3}, phantom, from=6-8, to=5-9]
	\arrow[""{name=24b, anchor=center, inner sep=0, pos=0.7}, phantom, from=6-8, to=5-9]
	\arrow[""{name=25a, anchor=center, inner sep=0, pos=0.3}, phantom, from=6-10, to=5-9]
	\arrow[""{name=25b, anchor=center, inner sep=0, pos=0.7}, phantom, from=6-10, to=5-9]
	\arrow[""{name=21b, anchor=center, inner sep=0, pos=0.7}, phantom, from=5-9, to=4-10]
	\arrow[""{name=16a, anchor=center, inner sep=0, pos=0.3}, phantom, from=4-10, to=5-11]
	\arrow[""{name=16b, anchor=center, inner sep=0, pos=0.7}, phantom, from=4-10, to=5-11]
	\arrow[""{name=22a, anchor=center, inner sep=0, pos=0.3}, phantom, from=5-11, to=6-10]
	\arrow[""{name=22b, anchor=center, inner sep=0, pos=0.7}, phantom, from=5-11, to=6-10]
	\arrow[draw={rgb,255:red,214;green,92;blue,92}, curve={height=-10pt}, dashed, no head, from=0b, to=5a]
	\arrow[draw={rgb,255:red,214;green,92;blue,92}, curve={height=7.5pt}, dashed, no head, from=0b, to=6a]
	\arrow[draw={rgb,255:red,214;green,92;blue,92}, curve={height=7.5pt}, dashed, no head, from=4b, to=0a]
	\arrow[draw={rgb,255:red,214;green,92;blue,92}, curve={height=7.5pt}, dashed, no head, from=6b, to=11a]
	\arrow[draw={rgb,255:red,214;green,92;blue,92}, curve={height=7.5pt}, dashed, no head, from=11b, to=4a]
	\arrow[draw={rgb,255:red,214;green,92;blue,92}, curve={height=7.5pt}, dashed, no head, from=1b, to=8b]
	\arrow[draw={rgb,255:red,214;green,92;blue,92}, curve={height=-7.5pt}, dashed, no head, from=1a, to=7a]
	\arrow[draw={rgb,255:red,214;green,92;blue,92}, curve={height=7.5pt}, dashed, no head, from=2b, to=10a]
	\arrow[draw={rgb,255:red,214;green,92;blue,92}, curve={height=-7.5pt}, dashed, no head, from=7b, to=12a]
	\arrow[draw={rgb,255:red,214;green,92;blue,92}, curve={height=7.5pt}, dashed, no head, from=8a, to=12b]
	\arrow[draw={rgb,255:red,214;green,92;blue,92}, curve={height=7.5pt}, dashed, no head, from=9b, to=2a]
	\arrow[draw={rgb,255:red,214;green,92;blue,92}, curve={height=-7.5pt}, dashed, no head, from=12b, to=9a]
	\arrow[draw={rgb,255:red,214;green,92;blue,92}, curve={height=-7.5pt}, dashed, no head, from=13b, to=8a]
	\arrow[draw={rgb,255:red,214;green,92;blue,92}, curve={height=-7.5pt}, dashed, no head, from=13a, to=10b]
	\arrow[draw={rgb,255:red,214;green,92;blue,92}, curve={height=7.5pt}, dashed, no head, from=14b, to=18a]
	\arrow[draw={rgb,255:red,214;green,92;blue,92}, curve={height=7.5pt}, dashed, no head, from=17b, to=14a]
	\arrow[draw={rgb,255:red,214;green,92;blue,92}, curve={height=7.5pt}, dashed, no head, from=18b, to=23a]
	\arrow[draw={rgb,255:red,214;green,92;blue,92}, curve={height=7.5pt}, dashed, no head, from=23b, to=17a]
	\arrow[draw={rgb,255:red,214;green,92;blue,92}, curve={height=7.5pt}, dashed, no head, from=15b, to=20b]
	\arrow[draw={rgb,255:red,214;green,92;blue,92}, curve={height=-7.5pt}, dashed, no head, from=15a, to=19a]
	\arrow[draw={rgb,255:red,214;green,92;blue,92}, curve={height=7.5pt}, dashed, no head, from=16b, to=22a]
	\arrow[draw={rgb,255:red,214;green,92;blue,92}, curve={height=7.5pt}, dashed, no head, from=21b, to=16a]
	\arrow[draw={rgb,255:red,214;green,92;blue,92}, curve={height=-7.5pt}, dashed, no head, from=19b, to=24a]
	\arrow[draw={rgb,255:red,214;green,92;blue,92}, curve={height=-7.5pt}, dashed, no head, from=24b, to=21a]
	\arrow[draw={rgb,255:red,214;green,92;blue,92}, curve={height=-7.5pt}, dashed, no head, from=25b, to=20a]
	\arrow[draw={rgb,255:red,214;green,92;blue,92}, curve={height=-7.5pt}, dashed, no head, from=25a, to=22b]
\end{tikzcd}\]}

We first look at the two leftmost quivers. In both cases, the cycle $C=dcba\in\Gamma$ is complete. In the top case, $C$ is weakly relation-isolated. However, it is not relation-isolated since $\rot^2(C)$ is not weakly relation-isolated as $f\rot^2(C)\in \Gamma$. In the bottom case, the path $fb$ is no longer a relation, and therefore $C$ is now relation-isolated. 

Consider next the two rightmost quivers with their indicated relations. Observe that the cycle $D=hgfedcba \in \Gamma$ is complete with both choices of relations. In the topmost case, this cycle is not weakly relation-isolated since $Dd\in\Gamma$ and $d$ is not the last arrow of $D$. Moreover, observe that $a\rot^4(D)\in\Gamma$, where $a$ is not the first arrow of $\rot^4(D)=dcbahgfe$. Both these issues are eliminated by removing the relation $ad$, as illustrated in the bottom right quiver. In this case, every rotation $\rot^i(D)$ of the cycle $D$ is weakly relation-isolated, and $D$ is hence relation-isolated.
\end{example}

It is worth noting that for gentle algebras, part \ref{G3} of the definition ensures that any complete cycle is relation-isolated. Consequently, the statement we prove for relation-isolated complete cycles in the lemma below holds for all complete cycles in the gentle case, as shown in \cite[Lemma~3.7]{ArticlicleHHgentle}.

\begin{lemma}\label{lem:angleC}
    Assume \Cref{setup}. Let $C\in\Gamma$ be a relation-isolated complete cycle of length~$m$ and period $r$. Let $\langle\!\langle C \rangle \!\rangle$ denote the sum
   $$ \langle\!\langle C \rangle\!\rangle := \sum_{i=0}^{r-1} (-1)^{im} \cdot \bigl(\operatorname{rot}^i(C),\, e_{s(\operatorname{rot}^i(C))}\bigr) \in \Bbbk(\Gamma_m \parallel \B).$$
    Then we have that
    $$
        d^m(\langle\!\langle C\rangle\!\rangle) = (bC, b) -(-1)^m(bC,b),
    $$
    where $b$ is the first arrow of $C$.
\end{lemma}

\begin{proof}
     Let $C = c_r\dots c_1 \dots\dots c_r\dots c_1$ be a relation-isolated complete cycle of length $m$ and period $r$. We compute the differential of $\langle\!\langle C\rangle \!\rangle$ as
    \begin{align*}        
      d^m(\langle\!\langle C\rangle \!\rangle) &= \big((c_1C,c_1)-(-1)^m(Cc_{r},c_{r})\big) \\&+ (-1)^m\big((c_r\rot(C),c_{r}) - (-1)^m(\rot(C)c_{r-1}, c_{r-1})\big)+\cdots\\
      & +(-1)^{(r-2)m}\big((c_3\rot^{r-2}(C),c_3)-(-1)^m(\rot^{r-2}(C)c_2,c_2)\big)\\
      &+(-1)^{(r-1)m}\big((c_2\rot^{r-1}(C),c_2)-(-1)^m(\rot^{r-1}(C)c_1, c_1)\big)\\
      &=(c_1C,c_1) -(-1)^{rm}(c_1C,c_1).
    \end{align*}
In the computation above, we have used the fact that rotating a cycle once and composing the first arrow on the left is the same as not rotating and composing the last arrow on the right. Note that no other pairs than the ones listed can appear in the sum because $C$ is relation-isolated. This, along with the alternating signs, results in all summands canceling except for the first and last term. Finally, observe that because $r$ divides $m$, we have $(-1)^{rm } = (-1)^m$, and the statement holds. 
\end{proof}

Throughout the rest of the paper, we use the notation $\langle\!\langle C\rangle\!\rangle$ for the sum defined as in the lemma above. An important consequence of \cref{lem:angleC} is that for a relation-isolated complete cycle $C$, the sum $\langle\!\langle C\rangle\!\rangle$ is a cocycle precisely when the length of $C$ is even or the characteristic of the field is $2$. 

In the following lemma, we consider an arbitrary irreducible cocycle of rank higher than~$1$ and identify some properties it must exhibit. Analogous statements that hold in the gentle case are discussed as part of the proof of \cite[Proposition~3.9]{ArticlicleHHgentle}. We later use \cref{lem:m_coc_r} 
to prove \Cref{lem:m_coc_r_0} and \Cref{lem:m_coc_r_1}, which describe the forms a cocycle of rank higher than~$1$ that is not a coboundary can take. Cocycles of rank $1$ are treated in \cref{lem:m_rank1}. 

\begin{lemma}\label{lem:m_coc_r}
      Assume \Cref{setup} and let $m\geq2$. Let
      $$u= k_1(\gamma_1, \alpha_1) +\cdots + k_r(\gamma_r,\alpha_r)\in\Bbbk(\Gamma_m\parallel \B)$$ be an irreducible cocycle of rank $r\geq 2$, where the pairs $(\gamma_i, \alpha_i)\in\Gamma_m\parallel \B$ are pairwise different and the coefficients $k_i\in \Bbbk$ are non-zero for $i\in\{1,\dots,r\}$. Assume that $u$ is not a coboundary. Then the following statements hold:
      \begin{enumerate}[label=(\roman*), ref=(\roman*)] 
      \item\label{lem:mNotLoop}  The path $\gamma_i$ is not a power of a loop for $i\in\{1,\dots,r\}$.
      \item\label{lem:alph_idemp}We have that $\vert\alpha_i\vert\in\{0,1\}$ for $i\in\{1,\dots,r\}$.
      \item\label{lem:gam_cyc} If $\vert\alpha_1\vert=0$, then $\gamma_i$ is a weakly relation-isolated complete cycle for \mbox{$i\in\{1,\dots,r\}$}.
      \item \label{lem:gam_alph1} If $\vert\alpha_1\vert=1$, then there is a cycle $C_i\in \Gamma_{m-1}$ such that $\gamma_i = \alpha_iC_i$ or $\gamma_i = C_i\alpha_i$ for $i\in\{1,\dots,r\}$.
      \end{enumerate}
\end{lemma}

\begin{proof}
    We prove the four statements in the given order. Let $u$ be as in the result formulation and fix a pair $(\gamma_i,\alpha_i)$ for some $i\in\{1,\dots,r\}$. Since $u$ is irreducible and $r\geq2$, we know that ($\gamma_i,\alpha_i)$ is not a cocycle. There must therefore exist an arrow $b$ such that $(b\gamma_i, b\alpha_i)$ or $(\gamma_i b, \alpha_i b)$ is in $\Gamma_{m+1}\parallel\B$. We may without loss of generality assume $(b\gamma_i, b\alpha_i) \in \Gamma_{m+1}\parallel\B$. Since $u$ is a cocycle, there must also exist an arrow $a$ and an index $j\in\{1,\dots,r\}$ with $j\neq i$ 
    such that
    \begin{equation}\label{eq:m_coc_r_setup}
        (\gamma_ja, \alpha_j a) = (b\gamma_i, b\alpha_i) \text{ and } k_j = (-1)^mk_i.       
    \end{equation}

    To prove \ref{lem:mNotLoop}, we assume that $\gamma_i = c^m$ for a looping arrow $c$. If $\vert\alpha_i\vert = 0$, then (\ref{eq:m_coc_r_setup}) implies that $a=b=c$ and $(\gamma_j,\alpha_j)=(\gamma_i,\alpha_i)$, which is a contradiction since $j\neq i$. We can hence assume $\vert\alpha_i\vert\geq1$. The first equality in (\ref{eq:m_coc_r_setup}) now yields $a=c$ and $\gamma_j = bc^{m-1}$. Moreover, we get $\alpha_j c = b\alpha_i$, meaning that there must exist a cycle or an idempotent $\alpha$ such that $\alpha_i = \alpha c$ and $\alpha_j = b\alpha$. If $\vert \alpha\vert = 0$, then we have $\alpha_i=c$. However, the element $(c^m,c)$ is in itself a cocycle, so we have reached a contradiction. Hence, $\alpha$ must be a cycle. Consider now ${(c^{m-1}, \alpha)\in \Gamma_{m-1}\parallel \B}$. We know that composing with $b$ on the left and $c$ on the right of this element yields pairs in $\Gamma_m\parallel \B$, because both these pairs appear in $u$. By \Cref{rem:only_one_arrow}, these have to be the only summands in $d^{m-1}(c^{m-1}, \alpha)$. Therefore, we obtain
    $$
        k_jd^{m-1}(c^{m-1}, \alpha) = k_j(bc^{m-1}, b\alpha) -(-1)^{m-1} k_j(c^m, \alpha c) =  k_j(\gamma_j, \alpha_j) + k_i(\gamma_i, \alpha_i).
    $$
    Note that the last equality above holds by the second part of (\ref{eq:m_coc_r_setup}). This shows that the sum $k_j(\gamma_j, \alpha_j) + k_i(\gamma_i, \alpha_i)$ is a coboundary, and hence a cocycle. Since $u$ is irreducible, this cocycle must be equal to $u$, which is a contradiction since $u$ is assumed not to be a coboundary. We have now exhausted all possibilities, allowing us to conclude that $\gamma_i$ cannot be the power of a loop. This finishes the proof of \ref{lem:mNotLoop}.

    Our next aim is to prove \ref{lem:alph_idemp}. Recall that an irreducible cocycle is weight-homogeneous, as observed in \Cref{rem:w_homo}. Since all paths in $\Gamma_m$ have length $m$, this means that $\alpha_1,\dots,\alpha_r$ all have the same length. Assume that $\vert\alpha_i\vert \geq 2$. For the first equality in (\ref{eq:m_coc_r_setup}) to hold, there must be paths ${\gamma}\in\Gamma_{m-1}$ and ${\alpha}\in \B$ such that $\gamma_i = \gamma a$, $\gamma_j = b{\gamma}$, $\alpha_i = \alpha a$ and $\alpha_j = b \alpha$. Since $\vert\alpha_i\vert \geq 2$, we have $\vert\alpha\vert \geq 1$, so it follows from \Cref{rem:only_one_arrow} that
    $${k_j}d^{m-1}({\gamma}, \alpha) = k_j(b{\gamma}, b{\alpha}) - (-1)^{m-1}k_j({\gamma}a,{\alpha}a) = k_j(\gamma_j, \alpha_j) + k_i (\gamma_i, \alpha_i).$$
    Thus, the element $k_j(\gamma_j, \alpha_j) + k_i (\gamma_i, \alpha_i)$ is a coboundary, which again is a contradiction. Hence, the length of $\alpha_i$ must be at most $1$ for all $i$, showing \ref{lem:alph_idemp}.
    
    To prove \ref{lem:gam_cyc}, assume $\vert\alpha_1\vert=0$. Recall that this is equivalent to requiring that $\vert\alpha_i\vert=0$ for all $i \in \{1,\dots,r\}$. Consider the first equality in (\ref{eq:m_coc_r_setup}). We can immediately observe that $a=b$, and therefore $b$ must be the first arrow of $\gamma_i$. Since $b\gamma_i\in \Gamma$, this implies that $\gamma_i$ is a complete cycle. To see that $\gamma_i$ is weakly relation-isolated, consider an arrow $b'$ such that $b'\gamma_i \in \Gamma$. Then the pair $(b'\gamma_i, b') $ appears in $d^m(\gamma_i, \alpha_i)$. Since $u$ is a cocycle, there must be an $l \in \{1,\dots,r\}$ and an arrow $a'$ such that
    $$(\gamma_la', a') = (b'\gamma_i, b').$$
    Similarly as before, this yields that $b'$ is the first arrow of $\gamma_i$. Dual arguments in the case where $\gamma_i b' \in \Gamma$ allow us to conclude that $\gamma_i$ is weakly relation-isolated. 

    Finally, to show \ref{lem:gam_alph1}, let $\vert\alpha_1\vert=\vert\alpha_i\vert=\vert\alpha_j\vert=1$. The first equality in (\ref{eq:m_coc_r_setup}) then implies that $\alpha_i = a$ and $\alpha_j=b$. Moreover, there must exist a cycle $C_i\in \Gamma_{m-1}$ such that $\gamma_i = C_ia$ and $\gamma_j = bC_i$. Combining this yields the desired conclusion.
\end{proof}

Using the above lemma, we now move on to describing the irreducible higher rank $m$-cocycles that are not coboundaries. The two cases where the paths in $\B$ have length $0$ and length $1$ are treated separately in \Cref{lem:m_coc_r_0,lem:m_coc_r_1}, respectively. Note that these two lemmas cover all possibilities as the paths in $\B$ appearing in the cocycles cannot have length higher than $1$ by \cref{lem:m_coc_r}~\ref{lem:alph_idemp}. We begin with the length $0$ case, which means that we look at pairs of weight $-m$. The following result corresponds to \cite[Proposition~3.9]{ArticlicleHHgentle}. 

\begin{lemma}\label{lem:m_coc_r_0}
    Assume \Cref{setup} and let $m\geq2$. Let $u\in\Bbbk(\Gamma_m\parallel \B)$ be an irreducible cocycle of rank $r\geq2$. If $u$ has weight $-m$, then $$u= k\langle\!\langle C \rangle\!\rangle$$ for a relation-isolated complete cycle $C \in \Gamma_m$ of period $r$ and some non-zero $k\in \Bbbk$. Moreover, $m$ is even or $\mathrm{char}(\Bbbk) = 2$.
\end{lemma}

\begin{proof}
    Let $u\in\Bbbk(\Gamma_m\parallel \B)$ be an irreducible cocycle of rank $r\geq2$. We write $u$ as
    $$u= k_1(\gamma_1, \alpha_1) +\cdots + k_r(\gamma_r,\alpha_r),$$ 
    where the pairs $(\gamma_i, \alpha_i)\in\Gamma_m\parallel \B$ are pairwise different and the coefficients $k_i\in \Bbbk$ are non-zero for $i\in\{1,\dots,r\}$. Assume that $u$ has weight $-m$, meaning that $\vert\alpha_i\vert = \vert\gamma_i\vert -m = 0$ for all $i$. In particular, this yields that $u$ cannot be a coboundary.
    
     By \Cref{lem:m_coc_r} \ref{lem:gam_cyc}, we know that $\gamma_i$ is a weakly relation-isolated complete cycle for all $i\in \{1,\dots,r\}$. Using this fact to write out the differential of $u$, we get
     $$
        0 = d^m(u) = \sum_{i=1}^r k_i\big( (b_i\gamma_i,b_i)-(-1)^m(\gamma_ia_i,a_i) \big),
     $$
     where $b_i$ and $a_i$ denote the first and last arrows of $\gamma_i$, respectively. Since the pairs appearing in $u$ are pairwise different, there must exist a unique permutation $\pi$ of $\{1,\dots,r\}$ such that
     $$
     (b_{\pi(i)}\gamma_{\pi(i)}, b_{\pi(i)}) = (\gamma_i a_i, a_i) \text{ and } k_{\pi(i)} = (-1)^m k_i
     $$
     for all $i\in\{1,\dots,r\}$. Let $n = \operatorname{min}\{i\in \N \mid \pi^i(1)=1\}$. Then the $n$ numbers
     $$
        1, \pi(1),\dots,\pi^{n-1}(1)
     $$
     are pairwise different. It follows that
     $$
        \sum_{i=0}^{n-1}k_{\pi^i(1)}(\gamma_{\pi^i(1)}, \alpha_{\pi^i(1)})
     $$
     is a cocycle. As $u$ is irreducible, this sum must be equal to $u$, and we have $n=r$. From the equality $(b_{\pi(i)}\gamma_{\pi(i)}, b_{\pi(i)}) = (\gamma_i a_i, a_i)$, we see that $\gamma_{\pi(i)}=\rot(\gamma_i)$, implying that 
     $$\gamma_{\pi^i(1)} = \operatorname{rot}^i(\gamma_1).$$
     The cycles $\gamma_1, \rot(\gamma_1), \dots, \rot^{r-1}(\gamma_1)$ are pairwise different and rot$^r(\gamma_1) = \gamma_1$, as $r=n$. Thus, $C=\gamma_1$ is a complete cycle of length $m$ with period $r$. We know that all $\gamma_i$ are weakly relation-isolated. Since all rotations of $C$ appear in $u$, this implies that $C$ itself is relation-isolated. Moreover, note that
     $$
        k_{\pi^i(1)} = (-1)^{im}k_1
     $$
     for all $i\in \{1,\dots,r\}$. We conclude that
     $$
        u = \sum_{i= 0}^{r-1}k_{\pi^i(1)}(\gamma_{\pi^i(1)}, \alpha_{\pi^i(1)}) = k_1\sum_{i=0}^{r-1}(-1)^{im}\big(\operatorname{rot}^i(C),e_{s(\operatorname{rot}^i(C))}\big) = k_1 \langle\!\langle C\rangle\!\rangle.
     $$    
     Furthermore, we have $k_1 = (-1)^{rm}k_1$ as $\pi^r(1) =1$. Hence, we either need $rm$ to be even, which implies that $m$ is even as $r$ divides $m$, or $\mathrm{char}(\Bbbk) = 2$.
\end{proof}

As observed in the proof above, an $m$-cocycle of weight $-m$ cannot be a coboundary, because for every pair in the cocycle, it has an idempotent in the second entry. Therefore, the cocycles described in \cref{lem:m_coc_r_0} are not coboundaries in themselves. However, some cocycles of this form may span the same $1$-dimensional subspace of $\HH^m(A)$. The following result is observed for gentle algebras in \cite[Lemma~3.8]{ArticlicleHHgentle}. 

\begin{lemma}\label{lem:angle_rot}
    Assume \Cref{setup}. Let $C\in\Gamma_{{m}}$ be a relation-isolated complete cycle such that $\langle\!\langle C\rangle\!\rangle$ is a cocycle. For any integer $i$, we have
    $$\langle\!\langle \rot^i(C)\rangle\!\rangle = (-1)^{im}\langle\!\langle C\rangle\!\rangle.$$
    In particular, $\langle\!\langle \rot^i(C)\rangle\!\rangle$
    spans the same $1$-dimensional subspace of $\HH^m(A)$
    for all integers~$i$.
\end{lemma}

\begin{proof}
    Let $i$ be an integer, and consider a relation-isolated complete cycle $C\in\Gamma_{{m}}$ of period~$r$. We prove the equality 
    $$\langle\!\langle \rot^i(C)\rangle\!\rangle = (-1)^{im}\langle\!\langle C\rangle\!\rangle,$$
    from which the last part of the statement trivially follows. We have
    $$\langle\!\langle \rot^i(C)\rangle\!\rangle = \sum_{j=0}^{r-1}(-1)^{jm}\big(\rot^{i+j}(C), e_{s(\rot^{i+j}(C))}\big).$$
    Note that the sum $\langle\!\langle C \rangle\!\rangle$ contains exactly the same pairs. For an arbitrary $j\in \{0,\dots,r-1\}$, the pair $(\rot^{i+j}(C),e_{s(\rot^{i+j}(C))})$ appears with coefficient $(-1)^{jm}$ in $\langle\!\langle \rot^i(C)\rangle\!\rangle$ and with coefficient $(-1)^{(j+i)m} = (-1)^{im}(-1)^{jm}$ in $\langle\!\langle C\rangle\!\rangle$, which implies the desired equality. 
\end{proof}

From the above lemma, we see that relation-isolated complete cycles from the same circuit yield the same $1$-dimensional subspace of $\HH^m(A)$. Hence, when describing a basis of $\HH^m(A)$, only one representative should be picked from each such circuit.

We now move on to the case where we look at $m$-cocycles of weight $-m+1$, i.e.\ pairs where the elements in $\B$ have length $1$.

\begin{lemma}\label{lem:m_coc_r_1}
    Assume \Cref{setup} and let $m\geq 2$. Let $u\in\Bbbk(\Gamma_m\parallel \B)$ be an irreducible cocycle of rank $r\geq2$ that is not a coboundary. If $u$ has weight $-m+1$, then $$u = k\big((bC, b) + (-1)^{m} (Ca,a)\big)$$ for some non-zero $k\in\Bbbk$, a cycle $C\in \Gamma_{m-1}$ and arrows $b,a\in Q_1$ such that $ba\in \B$. Moreover, $b$ is not the first and $a$ is not the last arrow of $C$, respectively. 
\end{lemma}

\begin{proof}
    Let $u\in\Bbbk(\Gamma_m\parallel \B)$ be an irreducible cocycle of rank $r\geq2$ that is not a coboundary. We write $u$ as $$u= k_1(\gamma_1, \alpha_1) +\cdots + k_r(\gamma_r,\alpha_r),$$ where the pairs $(\gamma_i, \alpha_i)\in\Gamma_m\parallel \B$ are pairwise different and the coefficients $k_i\in \Bbbk$ are non-zero for $i\in\{1,\dots,r\}$. Assume that $u$ has weight $-m+1$, i.e.\ that $\vert\alpha_i\vert = \vert\gamma_i\vert -m+1 = 1$ for all $i$.
 
    By \Cref{lem:m_coc_r}~\ref{lem:gam_alph1}, we know that $(\gamma_1,\alpha_1) = (C\alpha_1, \alpha_1)$ or $(\gamma_1,\alpha_1) = (\alpha_1C, \alpha_1)$ for some cycle $C\in \Gamma_{m-1}$. We may without loss of generality assume that we are in the first case. There can be no arrow $a$ such that the pair $(C\alpha_1a, \alpha_1a)$ is in $ \Gamma_{m+1}\parallel\B$, as $\alpha_1a$ cannot both be in $\Gamma$ and in $\B$. Since $d^m(C\alpha_1, \alpha_1)\neq 0$ as $u$ is irreducible of rank $r \geq 2$, there must exist an arrow $b$ such that $(bC\alpha_1, b\alpha_1)\in \Gamma_{m+1}\parallel\B$. For $u$ to be a cocycle, there must then also exist a pair $(\gamma_i, \alpha_i)$ and an arrow $a$ such that $(\gamma_ia,\alpha_ia) =(bC\alpha_1, b\alpha_1)$ and $k_i = (-1)^mk_1$. Since $\vert\alpha_1\vert=\vert\alpha_i\vert=1$, it follows that $\alpha_1 = a$, $\alpha_i = b$ and  $\gamma_i = bC$. By \Cref{rem:only_one_arrow}, and the above arguments, we get
    $$
    d^m(k_1(\gamma_1,\alpha_1)+k_i (\gamma_i, \alpha_i)) = 0.
    $$
    Hence, by irreducibility, we have $u = k_i\big((bC, b) + (-1)^{m} (Ca,a)\big)$, where $ba\in \B$. Note that $a$ is not the last arrow of $C$, as $(Ca,a)$ would then be a cocycle. Similarly, $b$ cannot be the first arrow of $C$, and the statement holds.
 \end{proof}

Cocycles of the form $u = k((bC, b) + (-1)^{m} (Ca,a))$ as discussed in the above lemma contain pairs that either start or end with the same arrow, and they could hence feasibly be coboundaries. In \Cref{lem:bCb_complete} and \Cref{lem:bCb_non_complete}, we see that this is dependent on the rank $1$ cocycles, which we have not yet considered. We therefore aim to describe them in the following lemma, which corresponds to \cite[Proposition~3.10]{ArticlicleHHgentle} in the gentle case.

\begin{lemma}\label{lem:m_rank1}
      Assume \Cref{setup} and let $m\geq 2$. Any cocycle $u \in \Gamma_m\parallel \B$ that is not a coboundary satisfies one of the following conditions:
      \begin{enumerate}[label=(\roman*), ref=(\roman*)] 
      \item\label{cond:HHmi} The degree $m$ is even or $\mathrm{char}(\Bbbk) = 2$, and there is a relation-isolated complete cycle~$c$ of length $1$ such that $u=(c^m,e_{s(c)})$.
      \item\label{cond:HHmii} There is a cycle $C\in \Gamma_{m-1}$ and an arrow $b$ such that either $u= (bC,b)$ or $u=(Cb,b)$, and there exists no arrow $a$ such that $(bCa, ba)\in \Gamma_{m+1}\parallel\B$ or $(aCb,ab)\in \Gamma_{m+1}\parallel\B$, respectively.
      \item\label{cond:HHmiv} The element $u=(\gamma, \alpha)$ satisfies that $\gamma$ and $\alpha$ neither start nor end with the same arrow and $\alpha$ is a $\B$-maximal path.
      \item \label{cond:HHmv} We have $u= (\gamma, e_{s(\gamma)})$, where $\gamma$ is a $\Gamma$-maximal cycle. 
      \end{enumerate}

      Conversely, any element $u\in \Gamma_m\parallel \B$ satisfying one of the above conditions is a cocycle.
 \end{lemma}
 
 \begin{proof}
     Let $u=(\gamma,\alpha)\in\Gamma_m\parallel\B$ be a cocycle that is not a coboundary. Since $u$ is a cocycle, one of the following statements must hold:

     \begin{enumerate}[label=(\Alph*), ref=(\Alph*)] 
      \item\label{HHm_A} There exist arrows $a$ and $b$ such that $(b\gamma, b\alpha) = (\gamma a, \alpha a)\in \Gamma_{m+1}\parallel\B$ and we have \mbox{$1=(-1)^m$} in $\Bbbk$.
      \item\label{HHm_B} There exists no arrow $b$ such that $(b\gamma, b\alpha) \in \Gamma_{m+1}\parallel\B$ and no arrow $a$ such that \mbox{$(\gamma a, \alpha a)\in \Gamma_{m+1}\parallel\B$.}
      \end{enumerate}

We start by assuming that \ref{HHm_A} holds. The requirement on the field yields that either the degree $m$ is even or the characteristic of $\Bbbk$ is $2. $ The equality $$(b\gamma, b\alpha) = (\gamma a, \alpha a)$$ implies that $b=a=c$ and $\gamma=c^m$ for some looping arrow $c$ with $c^2\in I$. In particular, this means that $c$ is a complete cycle of length $1$. Moreover, since $c^2$ is a relation, it follows that $\alpha=e_{s(c)}$. There can be no arrow $b'\neq c$ such that $(b'\gamma, b')\in\ \Gamma_{m+1}\parallel\B$, because then there must exist some $a'\in Q_1$ such that $(b'\gamma, b') = (\gamma a', a')$, and this implies that $b'= a' = c$. Similarly, there can be no arrow $a'\neq c$ such that $(\gamma a',a')\in\Gamma_{m+1}\parallel \B. $ Hence, the cycle $c$ is relation-isolated and $(\gamma, \alpha)$ satisfies \ref{cond:HHmi}.

We next assume that \ref{HHm_B} holds. The argument is separated into three cases based on the length of $\alpha$. First, consider the case where $\vert\alpha\vert=0$. Then $\gamma$ must be a cycle. By \ref{HHm_B}, there exists no arrow $b$ such that $b\gamma \in \Gamma_{m+1}$ or $a$ such that $\gamma a \in \Gamma_{m+1}$, so $\gamma$ is $\Gamma$-maximal and the cocycle $u$ satisfies \ref{cond:HHmv}.
          
Now, let $\vert\alpha\vert=1$. Assume that $\alpha$ is neither the first nor the last arrow of $\gamma$. If $\alpha$ is not $\B$-maximal, then we may without loss of generality assume that there is an arrow $b$ such that $b \alpha\in\B$. By \ref{G2}, we then get $b \gamma\in \Gamma$ as $\alpha$ is not the last arrow of $\gamma$. This yields $(b \gamma,b \alpha)\in\Gamma_{m+1}\parallel\B$, contradicting \ref{HHm_B}. Therefore, the path $\alpha$ must be $\B$-maximal, and $u=(\gamma,\alpha)$ satisfies \ref{cond:HHmiv}. Next, assume instead that $\alpha$ is either the first or last arrow of $\gamma$. This means that $\gamma=\alpha C$ or $\gamma =C\alpha$ for some cycle $C\in \Gamma_{m-1}$. By \ref{HHm_B}, there can exist no arrow $a$ such that $(\alpha C a,\alpha a)\in \Gamma_{m+1}\parallel \B$ or $(aC\alpha,a\alpha )\in \Gamma_{m+1}\parallel \B$, respectively. Hence, $u = (\gamma,\alpha)$ satisfies \ref{cond:HHmii}.

Finally, let $\vert \alpha \vert \geq 2$. If $\alpha$ neither starts nor ends with the same arrow as $\gamma$, then $u=(\gamma,\alpha)$ \mbox{satisfies \ref{cond:HHmiv}} by analogous arguments as in the case $\vert \alpha \vert =1$. Assume hence that $\alpha=b\alpha'$ and $\gamma = b\gamma'$ for some arrow $b$ and paths $\alpha'\in \B$ and $\gamma'\in \Gamma_{m-1}$. As $(\gamma,\alpha)$ is not a coboundary, there must exist an arrow $a$ such that $(\gamma'a, \alpha' a)\in \Gamma_m\parallel\B$. However, since $\vert \alpha'\vert\geq 1$ and $\vert \gamma'\vert\geq 1$, we then get $(\gamma a, \alpha a)\in \Gamma_{m+1}\parallel \B$, which contradicts \ref{HHm_B}. A similar contradiction is reached if one instead assumes that $\alpha$ and $\gamma$ start with the same arrow.
    
Combining the arguments above, we can conclude that if $u=(\gamma, \alpha)$ is a cocycle and not a coboundary, then it satisfies one of the conditions in the statement. For the converse, assume that $u \in \Gamma_m\parallel \B$ satisfies one of the four conditions. If \ref{cond:HHmi} holds, then $u$ is a cocycle. In all other cases, condition \ref{HHm_B} is satisfied. Since any element satisfying~\ref{HHm_B} is a cocycle, this yields our desired conclusion.
\end{proof}

If one considers a rank $1$ cocycle $u \in \Gamma_m\parallel \B$ that satisfies one of the four conditions in the lemma above, it is only in case \ref{cond:HHmii} that $u$ could possibly be a coboundary. The question of how many of these cocycles contribute a dimension to Hochschild cohomology depends on the rank $2$ cocycles of a similar form. To make this precise, we introduce notation for a set including all the relevant cocycles.

\begin{definition}\label{def:U(C)}
    Let $m\geq2$ and consider a cycle $C\in\Gamma_{m-1}$ of period $p$.
    Let $\mathcal{U}(C)$ denote the set containing the following elements of $\Bbbk(\Gamma_m\parallel\B)$:
    \begin{itemize}
        \item the pairs $(b\rot^i(C),b)$ for any $i\in \{0,\dots,p-1\}$ and arrow $b\in Q_1$ such that there exists no $a\in Q_1$ with $(b\rot^i(C)a,ba)\in \Gamma_{m+1}\parallel\B$;
        \item the pairs $(\rot^i(C)a,a)$ for any $i\in \{0,\dots,p-1\}$ and arrow $a\in Q_1$ such that there exists no $b\in Q_1$ with $(b\rot^i(C)a,ba)\in \Gamma_{m+1}\parallel\B$;
        \item the elements $(b\rot^i(C),b) + (-1)^m(\rot^i(C)a,a)$ for any $i\in \{0,\dots,p-1\}$ and arrows $a,b\in Q_1$ such that $ba\in \B$.
    \end{itemize}
\end{definition}

If the cycle $C$ in the definition above is not complete, then the description of $\mathcal{U}(C)$ simplifies as follows.

\begin{remark}
Consider a cycle $C\in\Gamma_{m-1}$ of period $p$ that is not complete. Then the only element $i \in \{0,\dots,p-1\}$ such that $\rot^i(C) \in \Gamma$ is $i=0$. In this case, the set $\mathcal{U}(C)$ hence contains the following elements of $\Bbbk(\Gamma_m\parallel\B)$:
    \begin{itemize}
        \item the pairs $(bC,b)$ for any arrow $b\in Q_1$ such that there exists no $a\in Q_1$ with $(bCa,ba)\in \Gamma_{m+1}\parallel\B$;
        \item the pairs $(Ca,a)$ for any arrow $a\in Q_1$ such that there exists no $b\in Q_1$ with $(bCa,ba)\in \Gamma_{m+1}\parallel\B$;
        \item the elements $(bC,b) + (-1)^m(Ca,a)$ for any arrows $a,b\in Q_1$ such that $ba\in\B$.
    \end{itemize}
\end{remark}

Note that for a cycle $C\in\Gamma_{{m-1}}$, all elements in $\mathcal{U}(C)$ are cocycles of weight $-m+1$. Moreover, all cocycles described in \Cref{lem:m_coc_r_1} and in part \ref{cond:HHmii} of \Cref{lem:m_rank1} are in the \mbox{$\Bbbk$-span} of an element in the set $\mathcal{U}(C)$.
In the following three lemmas, we answer the question of which elements of $\mathcal{U}(C)$ that should be included in a basis of $\HH^m(A)$. We split the investigation of this question into three steps, depending on whether the cycle $C$ is relation-isolated complete, non-relation-isolated complete or non-complete. \Cref{lem:bCb_rel_is,lem:bCb_complete,lem:bCb_non_complete} address these cases in said order. 

\begin{lemma}\label{lem:bCb_rel_is}
    Assume \Cref{setup} and let $m\geq2$. Consider a relation-isolated complete cycle $C\in\Gamma_{m-1}$ of period $p$ and let $b$ denote the first arrow of $C$. Let $Z\subseteq \HH^m(A)$ be the subspace spanned by the cohomology classes of the elements in $\mathcal{U}(C)$. 
    Then the cohomology class represented by $(bC,b)$ gives a basis of $Z$ if $m$ is odd or $\mathrm{char}(\Bbbk) = 2$. Otherwise, we have $Z=0$.
\end{lemma}

\begin{proof}
    Consider a relation-isolated complete cycle $C\in\Gamma_{m-1}$ of period $p$ and let \mbox{$Z\subseteq\HH^m(A)$} denote the subspace spanned by the cohomology classes of all elements in $\mathcal{U}(C)$. For each \mbox{$i\in\{0,\dots,p-1\}$}, let $b_i$ and $a_i$ be the first and last arrow of $\rot^i(C)$, respectively. Since $C$ is relation-isolated, the only arrows that can be concatenated with $\rot^i(C)$ to yield a path in $\Gamma$ are $b_i$ from the left and $a_i$ from the right. Moreover, we have $b_ia_i\notin \B$ as $C$ is complete. This implies that $\mathcal{U}(C)$ is the collection of pairs $(b_i\rot^i(C),b_i)$ and $(\rot^i(C)a_i,a_i)$ for all $i\in\{0,\dots,p-1\}$. 

    Let $V \subseteq \operatorname{Ker}d^m$ be the subspace spanned by the elements in $\mathcal{U}(C)$, and observe that $Z$ is the image of $V$ under the quotient map to $\HH^m(A)$. Denote the subspace of $\operatorname{Im}d^{m-1}$ spanned by the set
    \[
    \big\{d^{m-1}(\rot^i(C),e_{s(\rot^i(C))}) \mid i\in \{0,\dots,p-1\}\big\}
    \]
    by $W$. By the definition of the differential, we deduce that $V \cap \operatorname{Im}d^{m-1} = W$, and hence $Z \simeq V\hspace{0.01em}/\hspace{0.1em}W$.
    
    As coboundaries are zero in cohomology, we look at the set of equations
     $$
        d^{m-1}\big(\rot^i(C),e_{s(\rot^i(C))}\big) = 0 \text{ for } i\in \{0,\dots,p-1\}.
    $$
    From the definition of the differential, we know that
    $$
        d^{m-1}\big(\rot^i(C),e_{s(\rot^i(C))}\big)= (b_i\rot^i(C),b_i)-(-1)^{m-1}(\rot^i(C)a_i, a_i).
    $$
    Note that $(\rot^i(C)a_i,a_i)=(b_{i+1}\rot^{i+1}(C),b_{i+1})$, where $b_{i+1}=a_i$ is the first arrow of $\rot^{i+1}(C)$. This implies that in cohomology, all the cocycles in $\mathcal{U}(C)$ span the same subspace of $\HH^m(A)$. The matrix corresponding to the above system of equations can be presented as the $p \times p$\hspace{0.1em}-matrix
    {
    \addtolength{\abovedisplayskip}{0.3em}
    \addtolength{\abovedisplayshortskip}{0.3em}
    \addtolength{\belowdisplayskip}{0.3em}
    \addtolength{\belowdisplayshortskip}{0.3em}
    $$\begin{pmatrix}
    1 & (-1)^m & 0 & \cdots & 0 \\
    0 & 1 & (-1)^m & \cdots & 0 \\
    \vdots & \vdots & \vdots & \ddots & \vdots \\
    (-1)^m & 0 & 0 & \cdots & 1
    \end{pmatrix}\!.$$
    }
    Denote the above matrix by $\bf{M}$. This matrix reduces to
    {
    \addtolength{\abovedisplayskip}{0.3em}
    \addtolength{\abovedisplayshortskip}{0.3em}
    \addtolength{\belowdisplayskip}{0.3em}
    \addtolength{\belowdisplayshortskip}{0.3em}
    $$\begin{pmatrix}
    1 & (-1)^m & 0 & \cdots & 0& 0 \\
    0 & 1 & (-1)^m & \cdots & 0& 0 \\
    \vdots & \vdots & \vdots & \ddots & \vdots & \vdots\\
    0 & 0 & 0 & \cdots & 1 &(-1)^m \\
    0& 0&0&\cdots&0&x
    \end{pmatrix}\!,$$}%
where $x=0$ if $m$ is odd and $x=2$ if $m$ is even. To see this, note that if $m$ is even, then $p$ must be odd since $p$ divides $\vert C \vert =m-1$. Consequently, the rank of $\bf{M}$ is $p-1$ if $m$ is odd or $\mathrm{char}(\Bbbk) = 2$ and $p$ otherwise. This yields 
    \[
    \dim Z = \dim V - \dim W = p - \operatorname{rank} \bf{M} = \begin{cases}
1 & \text{if } m \text{ odd or } \mathrm{char}(\Bbbk) = 2, \\
0 & \text{otherwise}.
\end{cases}
    \]
Since all cocycles in $\mathcal{U}(C)$ span the same subspace of $\HH^m(A)$, we may choose $(bC,b)$ where $b$ is the first arrow of $C$ as a basis vector in the case where $\dim Z = 1$, which proves the result.
\end{proof}

We move over to the complete cycles that are not relation-isolated. For this, it is useful to introduce a specific subset of $\mathcal{U}(C)$ which we call the external cocycles. Note that although we define this subset for any cycle $C\in\Gamma$, the definition is most important in the case where $C$ is complete but not relation-isolated; see \Cref{rem:U(C)}. 

\begin{definition}\label{def:E(C)}
Let $m\geq2$ and consider a cycle $C\in\Gamma_{m-1}$ of period $p$. Let the set of \emph{external cocycles} be the subset $\mathcal{E}(C)\subseteq \mathcal{U}(C)$ containing the following elements of $\Bbbk(\Gamma_m\parallel\B)$:
    \begin{itemize}
        \item the pairs $(b\rot^i(C),b)$ 
        for any $i\in \{0,\dots,p-1\}$ and arrow $b\in Q_1$ that is not the first arrow of $\rot^i(C)$ such that there exists no $a\in Q_1$ with $(b\rot^i(C)a,ba)\in \Gamma_{m+1}\parallel\B$;
        \item the pairs $(\rot^i(C)a,a)$ for any $i\in \{0,\dots,p-1\}$ and arrow $a\in Q_1$ that is not the last arrow of $\rot^i(C)$ such that there exists no $b\in Q_1$ with $(b\rot^i(C)a,ba)\in \Gamma_{m+1}\parallel\B$;
        \item the elements $(b\rot^i(C),b) + (-1)^m(\rot^i(C)a,a)$ for any $i\in \{0,\dots,p-1\}$ and arrows $a,b\in Q_1$ such that $ba\in \B$ and where $b$ is not the first arrow and $a$ is not the last arrow of $\rot^i(C)$.
    \end{itemize}
\end{definition}

Before we start working with external cocycles, we observe two immediate facts. 

\begin{remark} \label{rem:U(C)}
Given a cycle $C\in \Gamma$, the following hold:
    \begin{enumerate}[label=(\roman*), ref=(\roman*)]
        \item If\label{rem:U(C)_rel_is} $C$ is relation-isolated complete, then $\mathcal{E}(C)$ is empty.
        \item If $C$ is not complete and $b$ is the first arrow of $C$, then 
        $bC\notin \Gamma$. The same is true for $Ca$, where $a$ is the last arrow of $C$. This implies that $\mathcal{U}(C)=\mathcal{E}(C)$ as all cocycles in $\mathcal{U}(C)$ are external. For consistency of terminology, we nevertheless refer to external cocycles when considering non-complete cycles. 
    \end{enumerate}
\end{remark}

We now consider a complete cycle $C$ that is not relation-isolated and aim to describe which cocycles in $\mathcal{U}(C)$ contribute a dimension to Hochschild cohomology.

\begin{lemma}\label{lem:bCb_complete}
    Assume \Cref{setup} and let $m\geq2$. Consider a complete cycle $C\in\Gamma_{m-1}$ of period $p$ that is not relation-isolated. Let $Z\subseteq \HH^m(A)$ be the subspace spanned by the cohomology classes of the elements in $\mathcal{U}(C)$. Then $Z$ has a basis consisting of the cohomology classes of the pair $(bC,b)$ for $b$ the first arrow of $C$ and all but one of the elements in $\mathcal{E}(C)$.
\end{lemma}

\begin{proof}
    Consider a complete cycle $C$ of period $p$ that is not relation-isolated. Let \mbox{$Z\subseteq\HH^m(A)$} be the subspace spanned by the cohomology classes of the elements in $\mathcal{U}(C)$. Moreover, consider the subspace $V \subseteq \operatorname{Ker}d^m$ spanned by $\mathcal{U}(C)$, and note that $Z$ is the image of $V$ under the quotient map to $\HH^m(A)$. Denote the subspace of $\operatorname{Im}d^{m-1}$ spanned by the set 
    $$\big\{d^{m-1}(\rot^i(C),e_{s(\rot^i(C))}) \mid i\in \{0,\dots,p-1\}\big\}$$
    by $W$. It follows from the definition of the differential and $\mathcal{U}(C)$ that $V \cap \operatorname{Im}d^{m-1} = W$, which yields $Z \simeq V\hspace{0.01em}/\hspace{0.1em}W$.
    
    As coboundaries are zero in cohomology, we consider the set of equations
    $$
        d^{m-1}\big(\rot^i(C),e_{s(\rot^i(C))}\big) = 0 \text{ for } i\in \{0,\dots,p-1\}.
    $$
    Writing out the differential for some $i\in\{0,\dots,p-1\}$ gives 
    \begin{equation}\label{eq:giving_matrix}
        (b_i\rot^i(C),b_i)-(-1)^{m-1}(\rot^i(C)a_i, a_i) + \sum_{j=1}^{n_i}\pm u_j^i=0,
    \end{equation}
    where $\{u_j^i\}_{j=1}^{n_i}\subseteq\mathcal{E}(C)$ are all the external cocycles containing the specific rotation $\rot^i(C)$, while $b_i$ and $a_i$ are the first and last arrow of $\rot^i(C)$, respectively. For convenience, we refer to the cocycles that are not external as \emph{internal}. Note that any internal cocycle is of the form described in the first and second part of \cref{def:U(C)} since $C$ is complete. Recall furthermore that we have
    $$
    (\rot^i(C)a_i,a_i)=(b_{i+1}\rot^{i+1}(C),b_{i+1}),
    $$ 
    where $b_{i+1}=a_i$ is the first arrow of $\rot^{i+1}(C)$. It follows that $\dim V = p + \vert \mathcal{E}(C) \vert$ since all the external cocycles are pairwise disjoint. 

    We now consider the matrix $\bf{M}$ associated to the set of equations (\ref{eq:giving_matrix}), where we choose to put the $p$ columns corresponding to the internal cocycles on the left-hand side and the \mbox{$n=\sum_{i=0}^{p-1} n_i = \vert\mathcal{E}(C)\vert$} columns corresponding to external cocycles on the right-hand side. This yields a block matrix
    $$
    \bf{M} = 
    {\setlength{\arraycolsep}{2pt}
    \begin{pmatrix}
         \bf{M_{int}} & \bf{M_{ext}}
    \end{pmatrix}}\!,
    $$
    where the $p\times p$\hspace{0.1em}-matrix $\bf{M_{int}}$ is given as the matrix that is denoted by $\bf{M}$ in the proof of \cref{lem:bCb_rel_is}. The block $\bf{M_{ext}}$ is a $p\times n$\hspace{0.1em}-matrix with exactly one non-zero entry per column, which is either $1$ or $(-1)^m$. Noting that every row of the matrix $\bf{M_{int}}$ must be used in the row reduction described in the proof of \cref{lem:bCb_rel_is}, this allows us to conclude that the last row in the reduced matrix of $\bf{M} = 
    {\setlength{\arraycolsep}{2pt}
    \begin{pmatrix}
         \bf{M_{int}} & \bf{M_{ext}}
    \end{pmatrix}}$ has a non-zero entry in all the rightmost $n$ positions. This reduced matrix hence looks like
    {
    \addtolength{\abovedisplayskip}{0.3em}
    \addtolength{\abovedisplayshortskip}{0.3em}
    \addtolength{\belowdisplayskip}{0.3em}
    \addtolength{\belowdisplayshortskip}{0.3em}
    $$\begin{pmatrix}
    1 & (-1)^m & 0 & \cdots & 0& 0 \\
    0 & 1 & (-1)^m & \cdots & 0& 0 \\
    \vdots & \vdots & \vdots & \ddots & \vdots & \vdots && \bf{M_{ext}'}\\ 
    0 & 0 & 0 & \cdots & 1 &(-1)^m \\
    0& 0&0&\cdots&0&x & \pm 1&\cdots &\pm 1
    \end{pmatrix}\!,$$}%
    where $x=0$ if $m$ is odd and $x=2$ if $m$ is even, while $\bf{M_{ext}'}$ is the matrix given by the first $p-1$ rows of the reduced version of $\bf{M_{ext}}$. In all cases, we can conclude that the rank of $\bf{M}$ is $p$ and that
    \[
    \dim Z = \dim V - \dim W = p + \vert \mathcal{E}(C) \vert - \operatorname{rank} M = n.
    \]
    
From the shape of the reduced matrix, we see that when $m$ is odd, any set consisting of the cohomology classes of all but one of the elements in $\mathcal{E}(C)$ together with one of the internal cocycles span $Z$. Since this set contains $\vert \mathcal{E}(C) \vert = n$ elements, it is also linearly independent and hence a basis of $Z$. If $m$ is even, we get the same situation as above if $\mathrm{char}(\Bbbk) = 2$. Otherwise, we could also have chosen the full set $\mathcal{E}(C)$ as a basis of $Z$. However, the shape of the reduced matrix in this case shows that we can also choose to replace one external cocycle by an internal one. Since both choices are free in all cases, the statement holds.
\end{proof}

The only remaining case to consider is the non-complete cycles. 

\begin{lemma}\label{lem:bCb_non_complete}
      Assume \Cref{setup} and let $m\geq2$. Consider a non-complete cycle $C\in\Gamma_{m-1}$ and let $Z\subseteq\HH^m(A)$ be the subspace spanned by the cohomology classes of the elements in $\mathcal{U}(C)$. Then $Z$ has a basis consisting of the cohomology classes of all but one of the cocycles in $\mathcal{E}(C)$.
\end{lemma}

\begin{proof}
    Let $C\in \Gamma_{m-1}$ be a cycle that is not complete and consider the subspace $Z\subseteq\HH^m(A)$ spanned by the cohomology classes of all elements in $\mathcal{U}(C)$. Denote the external cocycles by $u_i \in \mathcal{E}(C)$ for $i \in \{1,\dots, n\}$, where $n=\vert \mathcal{E}(C) \vert=\vert \mathcal{U}(C) \vert$. Since non-trivial rotations of $C$ are not in $\Gamma_{m-1}$, it suffices to consider the coboundary
    $$
        d^{m-1}(C,e_{s(C)}) = \sum_{i=1}^n\pm u_i.
    $$
    This allows us to conclude that $n-1$ of the cocycles $\{u_i\}_{i=1}^n$ contribute a dimension to $Z$, where the choice of which to exclude to get a basis is free.
\end{proof}

\Cref{lem:bCb_rel_is,lem:bCb_complete,lem:bCb_non_complete} cover all possibilities for a cycle $C\in\Gamma_{m-1}$. We are hence ready to describe a basis of $\HH^m(A)$ and prove the main result of this section. To simplify the statement of \Cref{thm:HHm}, we first introduce the following notation. Let $\mathcal{C}(\Gamma)$ be the set of all complete circuits in $Q$. For each element in $\mathcal{C}(\Gamma)$, choose one cycle in the circuit arbitrarily as a representative. Denote the set of these representatives by $\overline{\mathcal{C}}(\Gamma)$. For each natural number $m$, we let $\overline{\mathcal{C}}_m(\Gamma)$ be the subset of $\overline{\mathcal{C}}(\Gamma)$ consisting of length $m$ cycles.

\begin{theorem}\label{thm:HHm}
    Assume \Cref{setup} and let $m\geq2$. The $\Bbbk$-vector space $\HH^m(A)$ has a basis consisting of the cohomology classes of the following elements in $\Bbbk(\Gamma_m\parallel\B)$: 

    \begin{enumerate}[label=\textit{\textbf{\arabic*}}, leftmargin=*, itemsep=6pt, ref=\textit{\textbf{\arabic*}}]
        \item\label{HHm1} the sums  $\langle\!\langle C \rangle\!\rangle$ for each relation-isolated cycle $C\in\overline{\mathcal{C}}_m(\Gamma)$ if $m$ is even or $\mathrm{char}(\Bbbk) = 2$;
        \item\label{HHm2} the pairs $(bC,b)$ for each relation-isolated cycle $C\in \overline{\mathcal{C}}_{m-1}(\Gamma)$, where $b$ is the first arrow of $C$, if $m$ is odd or $\mathrm{char}(\Bbbk) = 2$;
        \item\label{HHm3} for each non-relation-isolated cycle $C\in\overline{\mathcal{C}}_{m-1}(\Gamma)$, the following cocycles:
            \begin{itemize}
            \item the pair $(bC,b)$ for $b$ the first arrow of $C$;
            \item all but one of the cocycles in $\mathcal{E}(C)$.
            \end{itemize}
        \item \label{HHm4} for each non-complete cycle $C\in\Gamma_{m-1}$, all but one of the cocycles in $\mathcal{E}(C)$;
        \item \label{HHm6}the pairs $(\gamma, \alpha)$ where $\gamma$ and $\alpha$ neither start nor end with the same arrow and $\alpha$ is a $\B$-maximal path;
        \item \label{HHm5}the pairs $(C,e_{s(C)})$ where $C \in \Gamma_m$ is a $\Gamma$-maximal cycle.
    \end{enumerate}
\end{theorem}

\begin{proof}
Note first that all the listed elements are pairwise disjoint and that no element of the form described in \ref{HHm1}, \ref{HHm6} or \ref{HHm5} in the statement can appear as a summand in a coboundary. For the image under the differential $d^{m-1}$ to be something of the forms appearing in \ref{HHm2},~\ref{HHm3}~or~\ref{HHm4}, the input must consist of pairs of the form $(C,e_{s(C)}) \in \Gamma_{m-1}\parallel\B$ where $C$ is a cycle. By similar arguments as in the proof of \cref{lem:bCb_rel_is} (resp.\ \cref{lem:bCb_complete} or \cref{lem:bCb_non_complete}), we see that if $C$ is relation-isolated complete (resp.\ non-relation-isolated complete or non-complete), then $d^{m-1}(C,e_{s(C)})$ consists of terms of the form appearing in \ref{HHm2} (resp.\ \ref{HHm3} or \ref{HHm4}). By the linear independence established in \cref{lem:bCb_rel_is,lem:bCb_complete,lem:bCb_non_complete}, the arguments above imply that no non-trivial linear combination of the elements listed in the theorem is a coboundary, which again yields that the cohomology classes of the elements are linearly independent in $\HH^m(A)$.

To show that the cohomology classes of the elements in the statement span $\HH^m(A)$, recall that any $m$-cocycle is a pairwise disjoint sum of irreducible ones. We therefore aim to show that the cohomology class of any irreducible cocycle in $\Bbbk(\Gamma_m\parallel \B)$ is in the span of the cohomology classes of the cocycles listed in the theorem. Since coboundaries are zero in $\HH^m(A)$, it suffices to consider cocycles that are not coboundaries.

First, we consider the irreducible cocycles of rank greater than or equal to $2$ that are not coboundaries. \mbox{By part \ref{lem:alph_idemp}} of \Cref{lem:m_coc_r}, all such cocycles have weight either $-m$ or $-m+1$. In \Cref{lem:m_coc_r_0}, it is shown that in the weight $-m$ case, we must have $m$ even or $\mathrm{char}(\Bbbk) = 2$ and the cocycle is a scalar multiple of $\langle\!\langle C\rangle\!\rangle$ for a relation-isolated complete cycle $C{\in \Gamma_m}$. By \Cref{lem:angle_rot}, the cocycle is then also a scalar multiple of $\langle\!\langle \rot^i(C)\rangle\!\rangle$ for any $i \in \N_0$, meaning that it is a scalar multiple of one of the elements listed in \ref{HHm1}. In the weight $-m+1$ case, the cocycle is a scalar multiple of an element in $\mathcal{E}(C)$ for some cycle $C\in\Gamma_{m-1}$ by \Cref{lem:m_coc_r_1}, and this $C$ is not relation-isolated. It hence follows from \cref{lem:bCb_complete} and \cref{lem:bCb_non_complete} that the cohomology class of the cocycle is in the span of the cohomology classes of the elements listed in \ref{HHm3} or~\ref{HHm4}.

We move on to consider the irreducible cocycles of rank $1$ that are not coboundaries. Any such cocycle must satisfy one of the four conditions listed in \Cref{lem:m_rank1}. Observe that for a relation-isolated complete cycle $c$ of length~$1$, we have $\langle\!\langle c^m\rangle\!\rangle=(c^m,e_{s(c)})$. This means that if condition \ref{cond:HHmi} in \Cref{lem:m_rank1} holds, then the cocycle is of the form described in \ref{HHm1}. Moreover, \ref{HHm6} and \ref{HHm5} cover the cases where \ref{cond:HHmiv} or \ref{cond:HHmv} hold, respectively. If condition \ref{cond:HHmii} in \Cref{lem:m_rank1} holds, then the cocycle is contained in $\mathcal{U}(C)$ for some cycle $C \in \Gamma_{m-1}$. Its cohomology class is hence in the span of the cohomology classes of the elements listed in \ref{HHm2}, \ref{HHm3} or \ref{HHm4} by \Cref{lem:bCb_rel_is}, \cref{lem:bCb_complete} or \cref{lem:bCb_non_complete}, respectively.

Combined, we have shown that the cohomology class of any irreducible $m$-cocycle is in the span of the cohomology classes of the elements listed in the theorem. This implies that the cohomology classes of the elements span $\HH^m(A)$ and finishes the proof.
\end{proof}

The theorem above generalizes \cite[Proposition~3.11]{ArticlicleHHgentle}. The main difference when comparing to the gentle setup is the addition of the basis elements described in \ref{HHm3} and \ref{HHm4}. In particular, no cocycles of the form covered in \ref{HHm3} exist in the gentle case since any complete cycle is then relation-isolated. For \ref{HHm4}, there can be at most one external cocycle in the gentle case, which is then not included in the basis. Moreover, the third part of \cite[Proposition~3.11]{ArticlicleHHgentle} deals with pairs $(\gamma,\alpha)$ where $\gamma$ is $\Gamma$-maximal. As discussed before \Cref{prop:maximality}, imposing $\B$-maximality on $\alpha$ is less restrictive than requiring $\gamma$ to be $\Gamma$-maximal in the almost gentle setup. We therefore phrase our statement in \ref{HHm6} in terms of $\B$-maximality to include all the relevant cocycles. It is thus necessary to also consider the pairs where $\alpha$ is idempotent and cannot be $\B$-maximal. This is done separately in \ref{HHm5}. 

\subsection{Main result and examples}\label{sec:master}

Summarizing our work in \Cref{sec:lower} and \Cref{sec:higher}, we are now ready to present the main result of this paper. \Cref{thm:master} below gives a full description of a basis for the Hochschild cohomology of an almost gentle algebra. This generalizes the basis for the Hochschild cohomology of gentle algebras from \cite[Theorem~3.12]{ArticlicleHHgentle} in the finite-dimensional case.

\begin{theorem}\label{thm:master}
    Assume \Cref{setup} and let $T$ be a spanning tree of $Q$. The graded $\Bbbk$-vector space $\HH^*(A)$ has a basis consisting of the cohomology classes of the following cocycles of the complex $\Bbbk(\Gamma\parallel\B)$:
    \begin{enumerate}[label=\textit{\textbf{\arabic*}}, leftmargin=*, itemsep=6pt, ref=\textit{\textbf{\arabic*}}]
        \item\label{basis1} the element $1=\sum_{i\in Q_0}(e_i,e_i)$;
        \item\label{basis2} the pairs $(c,c)$ for $c\in Q_1 \setminus T$;
        \item\label{basis3} for each relation-isolated cycle $C\in \overline{\mathcal{C}}(\Gamma)$, the following cocycles: 
        \begin{itemize}
            \item the sum $\langle\!\langle C \rangle\!\rangle$ if the length of $C$ is even or $\mathrm{char}(\Bbbk) = 2$;
            \item the pair $(bC,b)$ for $b$ the first arrow of $C$ 
             if the length of $C$ is even or $\mathrm{char}(\Bbbk) = 2$.
        \end{itemize}
        \item \label{basis4}for each non-relation-isolated cycle $C\in\overline{\mathcal{C}}(\Gamma)$, the following cocycles:
            \begin{itemize}
            \item the pair $ (bC,b)$ for $b$ the first arrow of $C$;
            \item all but one of the cocycles in $\mathcal{E}(C)$.
            \end{itemize}
        \item\label{basis5} for each non-complete cycle $C\in \Gamma$, all but one of the cocycles in $\mathcal{E}(C)$;
        \item \label{basis6} the pairs $(\gamma,\alpha)$ where $\gamma$ and $\alpha$ neither start nor end with the same arrow and $\alpha$ is a $\B$-maximal path;
        \item\label{basis7} the pairs $(C,e_{s(C)})$ where $C\in \Gamma$ is a $\Gamma$-maximal cycle.
    \end{enumerate}
\end{theorem}

\begin{proof}
This result is obtained by combining \Cref{thm:HH0}, \Cref{thm:HH1} and \Cref{thm:HHm}. Note that the pairs described in \ref{basis6} in the above basis cover all pairs satisfying \ref{HH0_2} in \Cref{thm:HH0} and \ref{cond:HH1ii} in \Cref{thm:HH1}. Moreover, for a relation-isolated complete cycle of \mbox{length $1$}, i.e.\ a looping arrow $c$ as described in \ref{cond:HH1i} in \Cref{thm:HH1}, we have that $(c,e_{s(c)})= \langle\!\langle c\rangle\!\rangle$. Hence, the first part of \ref{basis3} covers \ref{cond:HH1i} of \Cref{thm:HH1}. Consequently, the presented cohomology classes form a basis of $\HH^*(A)$. 
\end{proof}

It is worth noting that the basis for the Hochschild cohomology of an almost gentle algebra described in the theorem above can be explicitly computed in terms of the quiver with relations. We return to the algebra from \Cref{ex:g_vs_ag} to illustrate this.

\begin{example}\label{ex:applying_basis} Consider the quiver
\[\begin{tikzcd}[row sep=2em, column sep=2em]
	1 && 3 \\
	& 2 && 4 \\
	6 && 5
	\arrow[""{name=0, anchor=center, inner sep=0}, "a", from=1-1, to=2-2]
	\arrow[""{name=1, anchor=center, inner sep=0}, "c", from=1-3, to=2-4]
	\arrow[""{name=4, anchor=center, inner sep=0}, "b", from=2-2, to=1-3]
	\arrow[""{name=5, anchor=center, inner sep=0}, "f", from=2-2, to=3-1]
	\arrow[""{name=6, anchor=center, inner sep=0}, "d", from=2-4, to=3-3]
	\arrow[""{name=10, anchor=center, inner sep=0}, "e", from=3-3, to=2-2]
	\arrow[""{name=0a, anchor=center, inner sep=0, pos=0.7}, phantom, from=1-1, to=2-2]
	\arrow[""{name=4a, anchor=center, inner sep=0, pos=0.3}, phantom, from=2-2, to=1-3]
	\arrow[""{name=4b, anchor=center, inner sep=0, pos=0.7}, phantom, from=2-2, to=1-3]
	\arrow[""{name=1a, anchor=center, inner sep=0, pos=0.7}, phantom, from=1-3, to=2-4]
	\arrow[""{name=1b, anchor=center, inner sep=0, pos=0.3}, phantom, from=1-3, to=2-4]
	\arrow[""{name=5a, anchor=center, inner sep=0, pos=0.3}, phantom, from=2-2, to=3-1]
	\arrow[""{name=6a, anchor=center, inner sep=0, pos=0.3}, phantom, from=2-4, to=3-3]
	\arrow[""{name=6b, anchor=center, inner sep=0, pos=0.7}, phantom, from=2-4, to=3-3]
	\arrow[""{name=10a, anchor=center, inner sep=0, pos=0.3}, phantom, from=3-3, to=2-2]
	\arrow[""{name=10b, anchor=center, inner sep=0, pos=0.7}, phantom, from=3-3, to=2-2]
	\arrow[color={rgb,255:red,214;green,92;blue,92}, curve={height=-7.5pt}, dashed, no head, from=0a, to=4a]
	\arrow[color={rgb,255:red,214;green,92;blue,92}, curve={height=7.5pt}, dashed, no head, from=1a, to=6a]
	\arrow[color={rgb,255:red,214;green,92;blue,92}, curve={height=7.5pt}, dashed, no head, from=5a, to=10b]
	\arrow[color={rgb,255:red,214;green,92;blue,92}, curve={height=7.5pt}, dashed, no head, from=4b, to=1b]
	\arrow[color={rgb,255:red,214;green,92;blue,92}, curve={height=7.5pt}, dashed, no head, from=6b, to=10a]
	\arrow[color={rgb,255:red,214;green,92;blue,92}, curve={height=7.5pt}, dashed, no head, from=10b, to=4a]
\end{tikzcd}\]
and denote it by $Q$. Let $I=\langle ba,cb,dc,ed,be,fe\rangle$ be the ideal generated by the relations indicated by the red dashed lines. The algebra $A =\Bbbk Q/I$ is almost gentle, but not gentle, as discussed in \Cref{ex:g_vs_ag}. Let $T$ be the spanning tree of $Q$ obtained by removing the arrow $d$. By \Cref{thm:master}, a basis for the Hochschild cohomology $\HH^*(A)$ is given by the cohomology classes of
\begin{itemize}
    \item the element $1=\sum_{i=1}^6(e_i,e_i)$,
    \item the pair $(d,d)$, and
    \item the pairs $(bC^n,b)$ for all $n\in\N$,
\end{itemize}
where we have chosen the representative $C=edcb$ for the single primitive complete circuit. Note that $\vert\mathcal{E}(C^n)\vert=1$ for $n\in\N$ since $(fC^n,f)-(C^na,a)$ is the only external cocycle \mbox{of $C^n$}.  
\end{example}

As a second example, we revisit the quiver from \Cref{ex:g_vs_ag_wild}, whose associated path algebra is known to be of wild representation type.

\begin{example}\label{ex:applying_basis_wild}
Let $Q$ denote the quiver
\[\begin{tikzcd}[row sep=1em, column sep=2.5em]
	1 && 2.
	\arrow["b", from=1-1, to=1-3]
	\arrow["a", shift left=3, curve={height=-10pt}, from=1-1, to=1-3]
	\arrow["c", shift right=3, curve={height=10pt}, from=1-1, to=1-3]
\end{tikzcd}\]
The path algebra $A=\Bbbk Q$ is almost gentle, as pointed out in \Cref{ex:g_vs_ag_wild}. We choose the spanning tree $T$ of $Q$ given by the arrow $a$. By \Cref{thm:master}, one obtains a basis of $\HH^*(A)$ by taking the cohomology classes of
\begin{itemize}
    \item the element $1=(e_1,e_1)+(e_2,e_2)$,
    \item the pairs $(b,b)$ and $(c,c)$, and 
    \item the pairs $(a,b),\, (a,c),\, (b,a),\, (b,c),\, (c,a)$ and $(c,b)$.
\end{itemize}
In particular, observe that since all three arrows in $Q$ are parallel, we get multiple pairs as described in \ref{basis6} of \Cref{thm:master}.
\end{example}

\subsection{Applications}\label{sec: applications}

In this section, we give some applications of the main result. We start by using Hochschild cohomology to characterize almost gentle algebras of finite global dimension in \Cref{corr1}. This characterization is again an ingredient in the proof of \Cref{corr3}, where we provide an affirmative answer to Happel's question for almost gentle algebras. We move on to demonstrating that, unlike in the gentle case, there is no bound for the dimension of $\HH^m(A)$ for an almost gentle algebra; see \Cref{ex:not bounded}. In the final part, we employ \Cref{thm:master} to describe a basis for the Hochschild cohomology of a radical square zero algebra.

\Cref{corr1} below extends \cite[Corollary~3.14]{ArticlicleHHgentle} to the class of almost gentle algebras. It should be noted that the equivalence of \ref{end1i} and \ref{end1iii} is pointed out in \cite[Section~2]{almostGentle}, and that it can also be deduced from \cite[Theorem~3.13]{Homdimalgen}.

\begin{corollary}\label{corr1}
    Assume \Cref{setup}. The following statements are equivalent:
    \begin{enumerate}[label=(\roman*), ref=(\roman*)]
        \item\label{end1i} The algebra $A$ has finite global dimension.
        \item\label{end1ii} There exists an integer $m_0$ such that $\HH^m(A)=0$ for all $m\geq m_0$.
        \item\label{end1iii} There exists no complete cycle in $\Gamma$.
    \end{enumerate}
\end{corollary}
\begin{proof}
    We start by proving that \ref{end1iii} implies \ref{end1i}. Assume that $A$ has infinite global dimension and let $n = \vert Q_1\vert +1$. Since $A$ has infinite global dimension, there must exist two \mbox{$A$-modules} $M$ and $N$ and an integer $m\geq n$ such that $\Ext_A^m(M,N)\neq 0$. Recall that $\Gamma(A)$ denotes the Bardzell resolution of $A$. The complex $\Gamma(A)\otimes_A M$ is a projective resolution \mbox{of $M$}. Since $\Ext_A^m(M,N)\neq 0$, we know that 
    $$\Gamma_m(A) = A\otimes_{\Bbbk Q_0}\Bbbk \Gamma_m\otimes_{\Bbbk Q_0} A\neq0.$$ 
    In particular, there exists a path $\gamma\in \Gamma$ of length $m$. Since $m\geq\vert Q_1\vert+1$, the path $\gamma$ must contain at least one arrow $b$ twice. Hence, there must exist three paths $\gamma_1$, $\gamma_2$ and $\gamma_3$ in $\Gamma$ such that
    $$
        \gamma= \gamma_1 b\gamma_2b\gamma_3.
    $$
    From this, we can conclude that $b\gamma_2$ is a complete cycle in $\Gamma$.

    We move on to proving that \ref{end1ii} implies \ref{end1iii}. Assume that there exists a complete cycle $C\in \Gamma$ and let $m'$ denote its length. Then $C^n\in \Gamma$ is also a complete cycle for any $n\in \N$. If $C$ is relation-isolated, then we know from \Cref{thm:HHm} that $\langle\!\langle C^{2n}\rangle\!\rangle$ represents a non-zero cohomology class in $\HH^{2nm'}(A)$ for all $n\in \N$. Similarly, if $C$ is not relation-isolated, then $(bC^n,b)$ for $b$ the first arrow of $C$ represents a non-zero cohomology class in $\HH^{nm'+1}(A)$ for all $n\in \N$. Hence, there exists no integer $m_0$ such that $\HH^m(A)=0$ for all $m\geq m_0$.

    Finally, we show that \ref{end1i} implies \ref{end1ii}. Assume that $A $ has finite global dimension, and let $ m_0$ be $1$ more than the global dimension of $A$. We let $S_i$ and $S_j$ denote the simple \mbox{$A$-modules} corresponding to two vertices $i,j\in Q_0$. The complex $\Gamma(A)\otimes_AS_i$ is a projective resolution \mbox{of $S_i$}, and $\Ext_A^{m_0}(S_i,S_j)$ can hence be computed as the $m_0$-th cohomology of the complex \mbox{$\Hom_A(\Gamma(A)\otimes_AS_i, S_j)$}. As in the proof of \cite[Corollary~3.14]{ArticlicleHHgentle}, it follows from the definition of the differential of $\Gamma(A)$ that $\Hom_A(\Gamma(A)\otimes_AS_i, S_j)$ has trivial differential. As $m_0$ is greater than the global dimension of $A$, we have $\Ext_A^{m_0}(S_i,S_j) = 0$. Combined, this yields $\Hom_{A}(\Gamma_{m_0}(A)\otimes_A S_i,S_j)=0$. In particular, this implies that $\Gamma_{m_0}$ contains no path from $i$ to $j$. As $i$ and $j$ are chosen arbitrarily, this means that $\Gamma_m =\varnothing$ for any $m \geq m_0$, and we can deduce that $\HH^m(A)=0$.
\end{proof}

The above characterization tells us that an almost gentle algebra has finitely many non-zero Hochschild cohomology groups if and only if there are no complete cycles in $\Gamma$. This criterion can easily be verified by inspecting the quiver with relations. Note for instance that the algebra considered in \Cref{ex:applying_basis} has such a complete cycle, whereas the one discussed in \Cref{ex:applying_basis_wild} does not.

We next generalize \cite[Corollary~3.16~(ii)]{ArticlicleHHgentle} to the almost gentle setup. Together with \Cref{corr1}, this result will be used when addressing Happel's question in \cref{corr3}.

\begin{corollary}\label{corr2}
    Assume \Cref{setup}. If there exists an integer $m\geq \vert Q_1\vert +1$ such that $\HH^m(A)\neq 0$, then there exist infinitely many such integers.
\end{corollary}

\begin{proof}
    Let $m\geq \vert Q_1\vert + 1$. A path that is longer than $\vert Q_1\vert$ must repeat at least one arrow. Therefore, as discussed in the proof of \Cref{corr1}, any path in $\Gamma_m$ contains a complete cycle as a subpath. Assume that $\HH^m(A)\neq0$. This implies that $\Gamma_m \neq \varnothing$, and hence there exists a complete cycle $C\in \Gamma$ of length $m'\leq m$. The cycle $C^n$ is complete for any $n\in\N$, so we know that there exists a complete cycle of length $nm'$ for all $n\in\N$. By \Cref{thm:HHm}, there must then exist infinitely many non-zero Hochschild cohomology groups.
\end{proof}

Combining \Cref{corr1} and \Cref{corr2}, we obtain the following result, which is an analogue of \cite[Corollary~3.15]{ArticlicleHHgentle}. This yields an affirmative answer to Happel's question for the class of almost gentle algebras, and shows that $\HH^*(A)$ is finite-dimensional if and only if the three equivalent statements in \Cref{corr1} hold. 

\begin{corollary}\label{corr3}
    Assume \Cref{setup}. The Hochschild cohomology $\HH^*(A)$ is finite-dimensional if and only if the global dimension of $A$ is finite. 
\end{corollary}

\begin{proof}
    By \Cref{corr1}, the algebra $A$ has infinite global dimension if and only if there exists a complete cycle $C$ in $\Gamma$. Then $C^{2\vert Q_1\hspace{-0.05em}\vert}$ is a complete cycle of length at least $\vert Q_1 \vert + 1$, and there hence exists a non-zero Hochschild cohomology group of degree at least $\vert Q_1\vert + 1$ by \Cref{thm:HHm}. Then, by \Cref{corr2}, there are infinitely many non-zero groups, and the Hochschild cohomology is infinite-dimensional. Conversely, if the global dimension of $A$ is finite, then there are finitely many non-zero Hochschild cohomology groups by \Cref{corr1}. Moreover, each such group is finite-dimensional as $A$ is finite-dimensional. Therefore, the Hochschild cohomology is finite-dimensional, and the statement holds.
\end{proof}

A natural next question to ask is whether \cite[Corollary~3.16~(i)]{ArticlicleHHgentle} extends to the class of almost gentle algebras. This result states that there is a bound for the dimension of the Hochschild cohomology groups of a gentle algebra. However, in our more general setup, no such bound exists, as demonstrated by revisiting \Cref{ex:g_vs_ag_8}.

\begin{example}\label{ex:not bounded}
     Let $A=\Bbbk Q/I$ be the algebra considered in \Cref{ex:g_vs_ag_8}. In particular, the quiver $Q$ is given by
     \vspace{-0.2em}
\[\begin{tikzcd}[row sep=1.5em, column sep=1.8em]
	& 3 & \\
	2 && 4 \\
	9 & 1 & 8 \\
	5 && 7 \\
	& 6
	\arrow["c", from=1-2, to=2-3]
	\arrow["b", from=2-1, to=1-2]
	\arrow["d", from=2-3, to=3-2]
	\arrow["a", from=3-2, to=2-1]
	\arrow[""{name=0, anchor=center, inner sep=0}, "l", from=3-2, to=3-1]
	\arrow[""{name=1, anchor=center, inner sep=0}, "e", from=3-2, to=4-1]
	\arrow[""{name=2, anchor=center, inner sep=0}, "k", from=3-3, to=3-2]
	\arrow["f", from=4-1, to=5-2]
	\arrow[""{name=3, anchor=center, inner sep=0}, "h", from=4-3, to=3-2]
	\arrow["g", from=5-2, to=4-3]
	\arrow[""{name=0a, anchor=center, inner sep=0, pos=0.3}, phantom, from=3-2, to=3-1]
	\arrow[""{name=1a, anchor=center, inner sep=0, pos=0.3}, phantom, from=3-2, to=4-1]
	\arrow[""{name=2a, anchor=center, inner sep=0, pos=0.7}, phantom, from=3-3, to=3-2]
	\arrow[""{name=3a, anchor=center, inner sep=0, pos=0.7}, phantom, from=4-3, to=3-2]
	\arrow[draw={rgb,255:red,92;green,214;blue,92}, curve={height=7.5pt}, dashed, no head, from=1a, to=3a]
	\arrow[draw={rgb,255:red,92;green,214;blue,92}, curve={height=-7.5pt}, dashed, no head, from=0a, to=2a]
\end{tikzcd}\]
where the green dashed lines represent the only paths of length $2$ that are not in the \mbox{ideal $I$}. As discussed in \Cref{ex:g_vs_ag_8}, the algebra $A$ is almost gentle. All cycles in the quiver are of length $4n$ for some $n\in\N$. Observe that $C=dcba\in \Gamma_4$ is a complete cycle, while the cycle $D=hgfe\in\Gamma_4$ is not complete. Up to rotation, there are no other cycles in $\Gamma_4$. Note that $C$ and $D$ concatenate to a complete cycle $DC = hgfedcba\in \Gamma_8$.

In \cite[Corollary~3.16~(i)]{ArticlicleHHgentle}, the bound for the dimension of the Hochschild cohomology groups of a gentle algebra is given in terms of the number of primitive complete circuits, which is shown to be finite in the gentle case. In contrast to this, the almost gentle \mbox{algebra $A$} presented above has infinitely many primitive complete circuits. To see this, one can for instance observe that $DC^n \in \Gamma_{4n+4}$ represents a primitive complete circuit for any $n \in \N$. Noting further that $DC^n$ is not relation-isolated and that $\vert\mathcal{E}(DC^n)\vert = 2n+2$, \cref{thm:HHm} allows us to conclude that the sequence $(\dim \HH^m(A))_{m\geq0}$ is unbounded.
\end{example}

As a final application, we next employ our main result to describe a basis for the Hochschild cohomology of a radical square zero algebra. We say that an algebra $A=\Bbbk Q/I$ is \emph{radical square zero} if $I=J^2$, where $J$ denotes the arrow ideal of ${\Bbbk}Q$. In other words, we consider the algebra obtained by imposing all quadratic monomial relations on $Q$. This is a natural class of examples to consider since any radical square zero algebra is almost gentle.

Recall that a quiver is a cyclic orientation of $\Tilde{A}_n$ if it consists of just one oriented cycle of length $n+1$ and each vertex has valency $2$. This case is treated separately in \Cref{prop:A_n tilde} and \Cref{cor:A_n tilde}. We start by describing a basis of $\HH^*(A)$ for all other quivers.

\begin{corollary}\label{corr:RdSQZbasis}
    Let $Q$ be a quiver that is not a cyclic orientation of $\Tilde{A}_n$ for any $n\in\N_0$ and consider $A=\Bbbk Q/J^2$ where $J \subseteq \Bbbk Q$ is the arrow ideal. Let $T$ be a spanning tree of $Q$. The graded $\Bbbk$-vector space $\HH^*(A)$ has a basis consisting of the cohomology classes of the following cocycles of the complex $\Bbbk(\Gamma\parallel\B)$:
 \begin{enumerate}[label=\textit{\textbf{\arabic*}}, leftmargin=*, itemsep=6pt, ref=\textit{\textbf{\arabic*}}]
        \item \label{RdZ1}the element $1=\sum_{i\in Q_0}(e_i,e_i)$;    
      \item \label{RdZ2}the pairs $(c,c)$ for $c\in Q_1 \setminus T$;
 \item\label{RdZ3} for each cycle $C\in\overline{\mathcal{C}}(\Gamma)$, the following cocycles:
        \begin{itemize}
        \item the pair $ (bC,b)$ for $b$ the first arrow of $C$;
        \item all but one of the cocycles in $\mathcal{E}(C)$.
        \end{itemize}
        \item \label{RdZ4}the pairs $(\gamma,c)\in\Gamma\parallel Q_1$ where $\gamma$ neither starts nor ends with $c$.
 \end{enumerate}
\end{corollary}

\begin{proof}
Let $Q$ be a quiver that is not a cyclic orientation of $\Tilde{A}_n$ for any $n\in\N_0$, and consider $A=\Bbbk Q/J^2$ where $J \subseteq \Bbbk Q$ is the arrow ideal. As $A$ is almost gentle, we can apply \Cref{thm:master} to describe a basis of $\HH^*(A)$. 
  
Note that since $A$ is a radical square zero algebra, any cycle is complete and no cycle is \mbox{$\Gamma$-maximal}. Moreover, since $Q$ is not a cyclic orientation of $\Tilde{A}_n$, there exist no relation-isolated cycles. It follows that there can be no cocycles of the form described in \ref{basis3}, \ref{basis5} or \ref{basis7} of \Cref{thm:master}. The cohomology classes of the elements described in \ref{basis1}, \ref{basis2}, \ref{basis4} and \ref{basis6} hence give a basis of $\HH^*(A)$. It remains to observe that since the $\B$-maximal paths are precisely the arrows of~$Q$, part \ref{basis6} of \Cref{thm:master} simplifies to yield the description in~\ref{RdZ4} above.
\end{proof}

Using the basis described above, we next compute the dimension of each Hochschild cohomology group. This recovers \cite[Theorem~3.1]{RdSqZ}, slightly correcting the dimension in degree $1$, as was also done below \mbox{Proposition 3.8} in \cite{RadSqZCorrection}. We \mbox{let $Q_m$} denote the set of all paths of length $m$ in a quiver $Q$. 

\begin{corollary}\label{corr4}
    Let $Q$ be a quiver that is not a cyclic orientation of $\Tilde{A}_n$ for any $n\in\N_0$ and consider $A=\Bbbk Q/J^2$ where $J \subseteq \Bbbk Q$ is the arrow ideal. The dimension of $\HH^m(A)$ is given by:
$$
\dim \HH^m(A) = 
\begin{cases}
\vert Q_0\parallel Q_1\vert +1 & \text{if } m = 0, \\
\vert Q_1\parallel Q_1\vert -\vert Q_0\vert+1 & \text{if } m = 1, \\
\vert Q_m\parallel Q_1\vert-\vert Q_{m-1}\parallel Q_0\vert & \text{if } m \geq 2.
\end{cases}
$$
\end{corollary}

\begin{proof}
    Let $A=\Bbbk Q/J^2$ be a radical square zero algebra for a quiver $Q$ that is not a cyclic orientation of $\Tilde{A}_n$ for any $n\in\N_0$. We consider the basis of $\HH^*(A)$ described in \Cref{corr:RdSQZbasis}.

    Starting in degree $m = 0$, we have basis elements of the forms described in \ref{RdZ1} and \ref{RdZ4} of \Cref{corr:RdSQZbasis}. For any quiver, the element $1=\sum_{i\in Q_0}(e_i,e_i)$ contributes one dimension. From~\ref{RdZ4}, we must consider the pairs $(e_{s(c)},c)\in \Gamma_0\parallel Q_1$. There are $\vert Q_0\parallel Q_1\vert $ such pairs. Hence, the dimension of $\HH^0(A)$ is $$\vert Q_0\parallel Q_1\vert +1.$$

    Moving on to degree $m=1$, we again apply \Cref{corr:RdSQZbasis}. Pairs as described in \ref{RdZ1} and \ref{RdZ3} do not give basis elements for $\HH^1(A)$. From \ref{RdZ4}, we observe that any pair consisting of two different parallel arrows contributes one dimension to $\HH^1(A)$. Therefore, we get $\vert Q_1\parallel Q_1\vert-\vert Q_1\vert$ pairs satisfying \ref{RdZ4}. Moreover, since a spanning tree $T$ of $Q$ has $\vert Q_0\vert-1$ arrows, there are $\vert Q_1\vert -\vert Q_0\vert +1$ basis elements of the form described in \ref{RdZ2}. Combining this, we get that $\HH^1(A)$ has dimension $$\vert Q_1\parallel Q_1\vert-\vert Q_1\vert +\vert Q_1\vert -\vert Q_0\vert +1 = \vert Q_1\parallel Q_1\vert -\vert Q_0\vert +1.$$

    Finally, we consider degree $m\geq2$. From \Cref{corr:RdSQZbasis}, we conclude that only \ref{RdZ3} and~\ref{RdZ4} contribute basis elements to $\HH^m(A)$. Denote the number of basis elements of $\HH^m(A)$ of the form described in \ref{RdZ4} by $N$, and observe that any such element is in the set \mbox{$Q_m\parallel Q_1$}. To get basis elements of $\HH^m(A)$ from \ref{RdZ3}, the cycle $C$ in the description must be of length $m-1$. Since every path of length $2$ is a relation, the set $\mathcal{U}(C)$ contains no rank $2$ cocycles. Therefore, each element of $\mathcal{U}(C)$ is also in $Q_m\parallel Q_1$. Note furthermore that any pair in the set $Q_m\parallel Q_1$ is either of the form described in \ref{RdZ4} or an element of $\mathcal{U}(C)$ for some cycle $C\in\overline{\mathcal{C}}_{m-1}(\Gamma)$. Combined, this implies that $\vert Q_m\parallel Q_1\vert = N+ \sum_{C\in\overline{\mathcal{C}}_{m-1}(\Gamma)}\vert \mathcal{U}(C)\vert$. Since each cycle $C\in \overline{\mathcal{C}}_{m-1}(\Gamma)$ contributes $\vert \mathcal{E}(C)\vert$ basis vectors, we get a total of $\sum_{C\in\overline{\mathcal{C}}_{m-1}(\Gamma)}\vert \mathcal{E}(C)\vert$ basis elements from~\ref{RdZ3}. There are precisely as many non-external cocycles in $\mathcal{U}(C)$ as there are different rotations of $C$. The total number of such cocycles for all $C\in\overline{\mathcal{C}}_{m-1}(\Gamma)$ is therefore $\vert Q_{m-1}\parallel Q_0\vert$. Combining the $N$ pairs \mbox{satisfying \ref{RdZ4}} with the $\sum_{C\in\overline{\mathcal{C}}_{m-1}(\Gamma)}\vert \mathcal{U}(C)\vert$ cocycles and subtracting the $\vert Q_{m-1}\parallel Q_0\vert$ non-external cocycles, we obtain that the dimension of $\HH^m(A)$ is 
    $$N+\vert Q_m\parallel Q_1\vert - N - \vert Q_{m-1}\parallel Q_0\vert = \vert Q_m\parallel Q_1\vert - \vert Q_{m-1}\parallel Q_0\vert.$$
\end{proof}

We now move on to the case where the quiver in question is a cyclic orientation of $\Tilde{A}_n$.

\begin{corollary}\label{prop:A_n tilde}
    Let $Q$ be a cyclic orientation of $\Tilde{A}_n$ for any $n\in\N_0$ and consider \mbox{$A=\Bbbk Q/J^2$} where $J \subseteq \Bbbk Q$ is the arrow ideal. Let $C$ be a representative of the single primitive complete circuit of~$Q$. The graded $\Bbbk$-vector space $\HH^*(A)$ has a basis consisting of the cohomology classes of the following cocycles of the complex $\Bbbk(\Gamma\parallel\B)$:
 \begin{enumerate}[label=\textit{\textbf{\arabic*}}, leftmargin=*, itemsep=6pt, ref=\textit{\textbf{\arabic*}}]
    \item \label{RdZcrown1}the element $1=\sum_{i\in Q_0}(e_i,e_i)$;    
    \item \label{RdZcrown2}the pair $(c,c)$ for one arrow $c\in Q_1$;
    \item\label{RdZcrown3} for each $k \in \N$, the following cocycles: 
        \begin{itemize}
            \item the sum $\langle\!\langle C^k \rangle\!\rangle$ if $k(n+1)$ is even or $\mathrm{char}(\Bbbk) = 2$;
            \item the pair $(bC^k,b)$ for $b$ the first arrow of $C$ if $k(n+1)$ is even or $\mathrm{char}(\Bbbk) = 2$.
        \end{itemize}
    \item\label{RdZcrown4} the pair $(e_{s(C)},C)$ if $n=0$.
 \end{enumerate}
\end{corollary}

\begin{proof}
    Let $Q$, $A$ and $C$ be as described in the statement. As $A$ is almost gentle, we can use \Cref{thm:master} to determine a basis of $\HH^*(A)$. For this, observe first that $C$ is a relation-isolated complete cycle. As there are no non-relation-isolated, non-complete or $\Gamma$-maximal cycles, we can conclude that there exist no cocycles of the form described in \ref{basis4}, \ref{basis5} or \ref{basis7} of \Cref{thm:master}. The cohomology classes of the elements described in \ref{basis1}, \ref{basis2}, \ref{basis3} and \ref{basis6} hence give a basis of $\HH^*(A)$. The first two parts of \Cref{thm:master} yield \ref{RdZcrown1} and \ref{RdZcrown2} of the statement, where we, for the latter, observe that removing any arrow from $Q$ gives a spanning tree. For~\ref{basis3}, note that $C^k$ is a relation-isolated complete cycle of length $k(n+1)$ for any $k \in \N$ and that this gives a representative for each circuit in $Q$. Hence, the third part of \Cref{thm:master} simplifies to \ref{RdZcrown3} in the statement. Finally, the only possible pair of the form described in~\ref{basis6} is $(e_{s(C)},C)$ in the case where $n=0$ since the $\B$-maximal paths are precisely the arrows and any pair $(\gamma,\alpha) \in \Gamma\parallel Q_1$ where $\gamma$ is not an idempotent must satisfy that $\gamma$ and $\alpha$ share the same first and last arrow.
\end{proof} 

Applying \Cref{prop:A_n tilde}, we next compute the dimension of each Hochschild cohomology group in the case of $\Tilde{A}_n$, complementing \Cref{corr4}. This recovers Proposition~3.3 and Proposition~3.4 from \cite{RdSqZ}.

\begin{corollary}\label{cor:A_n tilde}
Let $Q$ be a cyclic orientation of $\Tilde{A}_n$ for any $n\in\N_0$ and consider \mbox{$A=\Bbbk Q/J^2$} where $J \subseteq \Bbbk Q$ is the arrow ideal. The following statements hold:

\begin{enumerate}[label=(\roman*), ref=(\roman*)]
    \item\label{Atildedim1} Assume $n = 0$. If $\mathrm{char}(\Bbbk) = 2$, then $\dim \HH^m(A) = 2$ for $m \in \N_0$. If $\mathrm{char}(\Bbbk) \neq 2$, then $\dim \HH^0(A) = 2$ and $\dim \HH^m(A) = 1$ for $m \geq 1$.
    \item\label{Atildedim2} Assume $n \neq 0$. We have that $\dim \HH^0(A)=\dim \HH^1(A)=1$. For $k\in \N$ and \mbox{$m = k(n+1)$}, we furthermore have $\dim \HH^m(A) = \dim \HH^{m+1}(A) = 1$ whenever $m$ is even or $\mathrm{char}(\Bbbk) = 2$. In all other degrees, the Hochschild cohomology is zero.
\end{enumerate}
\end{corollary}

\begin{proof}
    Note first that regardless of the assumption on $n$, the element described in part \ref{RdZcrown1} (resp.\ \ref{RdZcrown2}) of \cref{prop:A_n tilde} is a basis vector of $\HH^0(A)$ (resp.\ $\HH^1(A)$). For the elements of the form described in \ref{RdZcrown3} and \ref{RdZcrown4}, we consider the cases where $n$ is zero and non-zero separately. 

    We start by assuming $n=0$, i.e.\ that $Q$ consists of one vertex and one looping arrow. Denote this arrow by $b$. From \ref{RdZcrown4} we get that the pair $(e_{s(b)},b)$ is a basis vector of $\HH^0(A)$. It remains to consider the elements of the form described in \ref{RdZcrown3}. If $\mathrm{char}(\Bbbk) = 2$, then $\langle\!\langle b^k \rangle \!\rangle \in \HH^k(A)$ and $(b^{k+1},b) \in \HH^{k+1}(A)$ are basis vectors for all $k \in \N$. This allows us to conclude that $\dim \HH^m(A) = 2$ for every $m \in \N_0$. If $\mathrm{char}(\Bbbk) \neq 2$, then these two elements are in the basis only if $k(n+1)=k$ is even. This yields $\dim \HH^0(A) = 2$ and $\dim \HH^m(A) = 1$ for $m \geq 1$, which shows \ref{Atildedim1}.

    Assume next that $n \neq 0$. Then we have no basis element of the form described in \ref{RdZcrown4}. Let $k\in \N$ and set $m=k(n+1)$. From \ref{RdZcrown3} we get that $\langle\!\langle C^k \rangle \!\rangle \in \HH^m(A)$ and $(bC^k,b) \in \HH^{m+1}(A)$ for $b$ the first arrow of $C$ are basis vectors whenever $m$ is even or $\mathrm{char}(\Bbbk) = 2$, which yields~\ref{Atildedim2}.
\end{proof}

\begin{acknowledgements}This work was carried out as part of Reidar Br{\aa}then Kristoffersen's master's thesis \cite{meg2} supervised by Johanne Haugland. JH acknowledges support from the project `Pure Mathematics in Norway' funded by the Trond Mohn Research Foundation, as well as from the Alexander von Humboldt Foundation. Part of the work was moreover carried out during a research stay at the Centre for Advanced Study (CAS) in Oslo funded via the Young CAS program `Geometric Methods in Higher Homological Algebra'. 

The authors would like to thank Sibylle Schroll, Mads H. Sand{\o}y and {\O}yvind Solberg for helpful and inspiring discussions. They moreover thank Claude Cibils for pointing them to the correction of \cite[Theorem~3.1]{RdSqZ} for $n=1$ given in \cite{RadSqZCorrection}. The authors profited from use of the software QPA \cite{QPA} to verify hypotheses in explicit examples.
\end{acknowledgements}

\begin{AI}
The mathematical content of this paper was developed entirely by the authors. The manuscript was written by the authors, and the use of AI tools during the process was limited to providing minor comments and suggestions regarding language, grammar and spelling. At the final stage, an AI model was asked to review the finished manuscript, leading to the correction of some typos and minor issues. AI was additionally used to assist with some literature searches and in the creation of certain figures.
\end{AI}

\printbibliography[title={References}] 

\end{document}